\documentclass[a4paper,11pt]{amsart}

\usepackage[T1]{fontenc}
\usepackage{amssymb}
\usepackage[margin=2.3cm]{geometry}
\usepackage{hyperref}
\usepackage[shortlabels]{enumitem}
\usepackage[all]{xy}
\usepackage{tikz-cd}

\theoremstyle{plain}
\newtheorem{theorem}{Theorem}[section]
\newtheorem{proposition}[theorem]{Proposition}
\newtheorem{lemma}[theorem]{Lemma}
\newtheorem{corollary}[theorem]{Corollary}
\theoremstyle{definition}
\newtheorem{definition}[theorem]{Definition}
\theoremstyle{remark}
\newtheorem{remark}[theorem]{Remark}
\newtheorem{example}[theorem]{Example}
\newtheorem{situation}[theorem]{Situation}

\newcommand{\isoto}{\xrightarrow{\raisebox{-.5ex}[0ex][0ex]{$\sim$}}}
\renewcommand{\L}{\mathfrak{L}}
\newcommand{\Lring}{\L_{\rm ring}}

\DeclareMathOperator{\Frac}{Frac}

\numberwithin{equation}{section}

\title[Characterizing finitely generated algebras]{Characterizing finitely generated algebras\\
by a first-order sentence}

\author{Philip Dittmann, Arno Fehm and Aaron Iden}
\date{}
\address{Department of Mathematics, University of Manchester, Manchester M13 9PL, United Kingdom}
\email{philip.dittmann@manchester.ac.uk}
\address{Institut für Algebra, Technische Universität Dresden, 01062 Dresden, Germany}
\email{arno.fehm@tu-dresden.de}

\email{a.iden.math@proton.me}

\begin{document}

\begin{abstract}
Extending work of 
Aschenbrenner, Khélif, Naziazeno and Scanlon
for finitely generated rings,
we show that for many rings $A$,
every finitely generated $A$-algebra is characterized up to isomorphism within the class of such algebras
by a single first-order sentence in the language of rings with constants from $A$.
We prove this by first showing that for any finitely presented extension $A\subseteq B$ of infinite integral domains with transcendental fraction field extension $L/K$, the pair $(B,A)$ is bi-interpretable with $A$ together with a structure encoding the finite subsets of $K$.
\end{abstract}

\maketitle

\section{Introduction}

\noindent
One of the consequences of the finitary nature of first-order logic, as expressed by Gödel's completeness theorem,
is that 
first-order sentences alone
cannot characterize any infinite structure up to isomorphism.
However, there are algebraically interesting classes of structures where it does make sense to ask whether {\em within that class} the structures are characterized up to isomorphism by their first-order theory, or even by one first-order sentence.
For example, 
for {\em finitely generated} structures,
this has been studied in the case of
 groups \cite{Nies,Nies2},
profinite groups \cite{JL,NST},
rings \cite{AKNS}
and fields
\cite{DP}.
We recall the results on finitely generated rings (all rings and algebras in this work are commutative and unital):

\begin{theorem}[Aschenbrenner--Khélif--Naziazeno--Scanlon]\label{thm:intro_AKNS_qfa}
For every finitely generated ring $R$, there is an $\Lring$-sentence $\varphi_R$
such that for every finitely generated ring $R'$ we have
$R'\models\varphi_R$ if and only if $R'\cong R$.
\end{theorem}

Here, $\Lring=\{+,-,\cdot,0,1\}$ is the (first-order) language of rings.
The goal of this work is to generalize this result to classes of rings or algebras that are finitely generated over some base ring $A$, such as $A=\mathbb{C}$, $\mathbb{R}$, $\mathbb{Q}_p$ and $\mathbb{Z}_p$,
with Theorem~\ref{thm:intro_AKNS_qfa} being the case $A=\mathbb{Z}$.
Since all of these examples (beyond $\mathbb{Z}$) have uncountably many finitely generated ring extensions up to $A$-isomorphism, 
most of those cannot be characterized by one $\Lring$-sentence.
We therefore replace $\Lring$ by the language 
$\Lring(A)$
of $A$-algebras,
where for each $a\in A$ we have a new constant symbol, which in an $A$-algebra $B$ is interpreted as $a\cdot 1_B$.

\begin{theorem}\label{thm:intro_main}
Let $A$ be one of the following:
 \begin{enumerate}[(a)]
  \item a finitely generated field;
  \item an algebraically, real or separably closed field,
    with finite exponent of imperfection;
  \item a field with finite exponent of imperfection whose absolute Galois group is 
  finitely generated, virtually pro-nilpotent and pro-$S$
    for a finite set of prime numbers $S$;
  \item a field with finite exponent of imperfection whose absolute Galois group is free pro-$S$ on $2\leq e<\infty$ many generators for some set of prime numbers $S$;
  \item a defectless henselian discrete valuation ring with residue field as in (a)--(d), or its fraction field.
  \end{enumerate}
Then 
for every finitely generated $A$-algebra $B$
there exists an $\Lring(A)$-sentence $\varphi_B$ such that
for any finitely generated $A$-algebra $B'$ we have $B'\models\varphi_B$ if and only if $B'\cong B$ as $A$-algebras.
\end{theorem}

For example, the abovementioned $\mathbb{C}$ and $\mathbb{R}$ are covered both by (b) and by (c), 
and $\mathbb{Q}_p$ and $\mathbb{Z}_p$ by (e) in combination with (a).
We also give negative examples in Proposition \ref{prop:limitation}.
Important ingredients, both in our result and in \cite{AKNS}, are bi-interpretability statements. 
For $\mathbb{Z}$-algebras, one has the following complete characterization of bi-interpretability with~$\mathbb{N}$:

\begin{theorem}[Aschenbrenner--Khélif--Naziazeno--Scanlon]\label{thm:intro_AKNS_bi-interpret}
A finitely generated ring $R$ is bi-inter\-pretable with $(\mathbb{N},+,\cdot)$ precisely when $R$ is infinite,
the subspace $\operatorname{Spec}(R)\setminus\operatorname{Max}(R)$ is connected,
and $d\cdot{\rm Nil}(R)=0$ for some positive integer $d$.
\end{theorem}

In particular, every infinite finitely generated integral domain is bi-interpretable with $\mathbb{N}$,
which \cite{AKNS} use to first prove Theorem \ref{thm:intro_AKNS_qfa} for integral domains,
from which the general case is then derived.
We do not aim for a complete characterization in the case of $A$-algebras, but we too need a bi-interpretability result for integral domains on the way to Theorem \ref{thm:intro_main}.
In our general setting of $A$-algebras, the first question is which structure takes the place of $\mathbb{N}$, as in general even a finitely generated $A$-algebra which is an integral domain will be bi-interpretable neither with $\mathbb{N}$ nor with $A$. 
For example, in the case $A=\mathbb{R}$, one could take the well-studied structure $(\mathbb{R},\mathbb{Z})$, i.e.~the ring $\mathbb{R}$ with a predicate for the subring $\mathbb{Z}$, cf.~\cite[Exercise~37.6]{Kechris}.
But in order to keep the presentation as independent from $A$ as possible, we instead use a structure $(K_{\rm Fin},A)$ which encodes the fraction field $K$ of $A$ with sorts for the subring $A$ and the family of finite subsets of $K$.

\begin{theorem}\label{thm:intro_biinterpretation}
Let $A \subseteq B$ be a finitely presented extension of infinite integral domains,
and assume that ${\rm Frac}(B)$ is transcendental over $K:={\rm Frac}(A)$.
Then the structure $(B,A)$ in the two-sorted language of pairs of rings
is bi-interpretable with $(K_{\rm Fin},A)$.
\end{theorem}

This is proven in Section \ref{sec:biint}
and is used in Section \ref{sec:qfa_pairs}
to deduce a version of Theorem~\ref{thm:intro_main} for pairs of integral domains $(B,A)$.
The remaining work is then to eliminate the sort for $A$ in each of the cases (a)--(e) (Section~\ref{sec:qfa_integral})
and to derive the general case from the case of integral domains (Section~\ref{sec:qfa_algebras}).
Sections \ref{sec:prelim} and \ref{sec:KFin} provide preliminaries on interpretations and the structure $K_{\rm Fin}$.

\subsection*{Acknowledgements}

\noindent
This work originates in the PhD thesis \cite{Aaron_diss} of the third author, written between 01/2022 and 01/2025 at Technische Universität Dresden under the supervision of the first two authors, who also wrote this article.

In 10/2025, after starting work on this paper, the authors learnt from Tom Scanlon that he and Eudes Naziazeno too had been working on extending the results of \cite{AKNS} to finitely generated algebras over $\mathbb{C}$, unaware of \cite{Aaron_diss}.
The authors are grateful to Scanlon and Naziazeno for sharing their preliminary sketches and the constructive discussion, which led to the joint decision to publish the works separately,
as they have substantially different focus and generality.

Parts of this paper were written while the authors were participating in the trimester on ``Definability, decidability, and computability'' at the Hausdorff Institute Bonn, funded by the Deutsche Forschungsgemeinschaft (DFG, German Research Foundation) under Germany's Excellence Strategy – EXC-2047/1 – 390685813.
A.~F.~and A.~I.~were funded by the Deutsche Forschungsgemeinschaft (DFG) - 404427454.

\subsection*{AI declaration}

GPT 5.6 Sol, 6.2 Astra, 6.3 Astra, and Claude Opus 5.5 were used to check proofs and to search and analyze the existing literature.
All ideas are due to the authors, and all writing was done by the authors themselves.

\section{Preliminaries: Uniform expansions and interpretations}
\label{sec:prelim}

\noindent
By {\em definable} we always mean definable with parameters, unless specified otherwise.
We work in many-sorted first-order logic, for example as in \cite[Appendix B]{ADH},
and use a many-sorted version of the definition of interpretation in \cite[\S5.3]{Hodges}, cf.~\cite[Definition~5.2]{McEldowney},
although we generally allow parameters.
Accordingly, a \emph{$\emptyset$-interpretation} $\Gamma$ of an $\L'$-structure $B$ in an $\L$-structure $A$
consists of (parameter-free)
domain formulas $\partial_{\Gamma,s}$ 
and coordinate maps $f_{\Gamma,s}$
for each sort $s$ of $\L'$, 
and a defining formula $\phi_\Gamma$ for each unnested atomic $\L'$-formula $\phi$.
The domain formulas and the defining formulas, without the coordinate maps, form an interpretation of the language \(\mathfrak L'\) in the language \(\mathfrak L\) \cite[p.~217]{Hodges}. 
For every \(\mathfrak L\)-structure $A$ in which these formulas satisfy the admissibility conditions ${\rm Admis}(\Gamma)$, they determine an \(\mathfrak L'\)-structure $\Gamma(A)$,
in which the $s$-sort $\Gamma(A)_s$ is obtained as $\partial_{\Gamma,s}(A)$ modulo the definable equivalence relation $(x=y)_\Gamma$.
A $\emptyset$-interpretation of $B$ in $A$ thus amounts to such a $\Gamma$ together with an isomorphism $\Gamma(A)\isoto B$,
induced by the coordinate maps.
For a general interpretation of an $\L'$-structure $B$ in an $\L$-structure $A$, we allow parameters;
equivalently, this means a $\emptyset$-interpretation in the $\L(A)$-structure $A$, where every element
is named by a new constant symbol.
When speaking about definability in $A$, our arguments sometimes involve structures $\Gamma(A)$
obtained through interpretations;
this is harmless, since the sorts of $\Gamma(A)$ can be seen as imaginary sorts of $A$
after naming the parameters used in $\Gamma$ as constants
(cf.\ \cite[Theorem~5.3.1]{Hodges}).

Composition of interpretations works analogously to \cite[p.~218]{Hodges}.
A {\em self-interpretation}
of $A$ is an interpretation of $A$ in $A$.
An interpretation $\Gamma_1$ of $A$ in $B$
and an interpretation $\Gamma_2$ of $B$ in $A$ form a {\em bi-interpretation} if the composed self-interpretations $\Phi=\Gamma_1\circ\Gamma_2$ of $A$ and $\Psi=\Gamma_2\circ\Gamma_1$ of $B$ are homotopic to the respective identity self-interpretations,
i.e.~the isomorphism $\Phi(A)\isoto A$ is definable in $A$ (meaning that
the coordinate map $f_{\Phi,s}\colon\partial_{\Phi,s}(A)\rightarrow A_s$
is definable in $A$ for each sort $s$ of $\L$),
and similarly the isomorphism $\Psi(B)\isoto B$ is definable in $B$.
We stress again that all defining formulas allow parameters.
These notions of self-interpretation and bi-interpretation are the multi-sorted versions of
the ones considered in \cite[§2.2]{AKNS};
the versions discussed in \cite[§5.4(c)]{Hodges} are different.

Suppose $\L\subseteq\L'$.
As usual, we call an $\L'$-structure $A'$ an {\em expansion} of an $\L$-structure $A$,
if $A$ is a reduct of $A'$,
i.e.~$A_s=A'_s$
for each of the sorts $s$ in $\L$, 
and the interpretation of every symbol in $\L$ in $A$ coincides with the one in $A'$.
Sometimes we specify an expansion of $A$ by naming the new sorts and the interpretations of the new symbols.
We say that $A'$ is a {\em definable expansion} of $A$ if $A'$ is an expansion of $A$
and there is an interpretation $\Gamma$ of $A'$ in $A$
where 
$f_{\Gamma,s}={\rm id}_{A_s}$
for each sort $s$ of $\L$,
in other words $\Gamma(A)$ is an expansion of $A$,
if we identify each sort $A_s$ with $\{\{a\}:a\in A_s\}$,
the set of equivalence classes of the identity relation on $A_s$.
When we say that a class $\mathcal{A}$ of 
pairs $(A,A')$ of an
$\L$-structure $A$ and an $\L'$-expansion $A'$ of $A$
is {\em uniformly $\emptyset$-definable},
or (if $A'$ is uniquely determined from $A$) that the expansion $A'$ of $A$ is uniformly $\emptyset$-definable across this class of structures $A$,
we mean that there exists an interpretation $\Gamma$ of $\L'$ in $\L$ which for every $(A,A')\in\mathcal{A}$ witnesses, together with suitable coordinate maps, that $A'$ is a $\emptyset$-definable expansion of $A$.
A well-known example that will occur frequently is the fraction field of an integral domain $A$: 
the structure $(A,{\rm Frac}(A),\iota)$,
which has a new sort for ${\rm Frac}(A)$, and the embedding $\iota\colon A\rightarrow{\rm Frac}(A)$,
is uniformly $\emptyset$-definable in $A$
across the class of integral domains $A$.

All rings and fields will be seen as structures in the language $\Lring$ of rings, unless stated otherwise.
For an extension $A\subseteq B$ of rings,
we will consider $(B,A)$ as a structure in the \emph{language of pairs of rings}:
this is the two-sorted language with $\Lring$ on both sorts,
and a function symbol for the inclusion $\iota$ of the second sort in the first one.
In this spirit, we will always tacitly assume that if there is an inclusion between sorts, the corresponding inclusion map is part of the language.
Similarly, when we speak of an expansion of a structure $M$ with sort $A$ by some structure $B\supseteq A$, we implicitly mean that the inclusion map $\iota_{A,B}$ will be in the language of the expanded structure.
When we add constant symbols for elements of $A$, we add them to the $A$ sort.
Note that 
instead of working in this two-sorted language of pairs of rings,
we could view $(B,A)$ in a one-sorted language with a unary predicate for the subring $A$.
The difference between these viewpoints is harmless, since they differ by a parameter-free bi-interpretation.

As usual, we call an $A$-algebra $B$ {\em finitely generated} if there exists $n$ and a surjective $A$-algebra homomorphism $A[X_1,\dots,X_n]\rightarrow B$,
and {\em finitely presented} if there exists such a homomorphism whose kernel is a finitely generated ideal.
We call an extension of rings $A\subseteq B$ finitely generated or finitely presented if $B$ is finitely generated or finitely presented, respectively, as an $A$-algebra.

\section{Expansions by finite sets and finite sequences}
\label{sec:KFin}

\noindent
We will show that for many classes of finitely generated extensions of integral domains $A\subseteq B$, the expansion of $B$ by finite sequences in $A$ (or ${\rm Frac}(A)$) is uniformly $\emptyset$-definable. 
In this section we start by defining expansions of the {\em pair} $(B,A)$, first by finite subsets, and in a second step by finite sequences.

\begin{definition}
For a set $X$ we denote by ${\rm Fin}(X)$ the set of finite subsets of $X$.
For a structure $K$ we denote by $K_{\rm Fin}:=(K,{\rm Fin}(K),\epsilon)$ the expansion of $K$ by a new sort for ${\rm Fin}(K)$ and $\epsilon(x,X)\Leftrightarrow x\in X$ for $x\in K$, $X\in{\rm Fin}(K)$. 
  
\end{definition}

We start by expanding the pair $(B,A)$ by ${\rm Fin}({\rm Frac}(A))$.

\begin{lemma}\label{lem:inf-factors-noeth}
  Let $R$ be a noetherian domain.
  If $r_1,r_2,\ldots\in R\setminus R^\times$ are pairwise coprime in the sense that $(r_i,r_j)=R$ for all $i\neq j$,
  then $\bigcap_i(r_i)=(0)$.
\end{lemma}

\begin{proof}
Suppose $0\neq x\in\bigcap_i(r_i)$.
For every $n$, 
since $r_1,\dots,r_n$ are pairwise coprime, we have that $\bigcap_{i=1}^n(r_i)=\prod_{i=1}^n(r_i)$,
hence $x=r_1\cdots r_ny_n$ with $y_n\in R$.  
As $r_i\neq 0$ for all $i$,
we can cancel to get $y_n=r_{n+1}y_{n+1}$, hence $(y_1)\subsetneq (y_2)\subsetneq\dots$ is an infinite ascending sequence of ideals, which does not become stationary as $r_i\notin R^\times$ for every $i$, contradicting the assumption that $R$ is noetherian.
\end{proof}

\begin{proposition}\label{prop:alg-to-Kfin}
Let $\mathcal{P}$
be the class of pairs of integral domains $(B,A)$
where 
\begin{enumerate}
    \item $B$ is 
    finitely generated over its subring $A$, and
    \item $L:={\rm Frac}(B)$ is transcendental over $K:={\rm Frac}(A)$.
\end{enumerate}
Then 
 the expansion
 of $(B,A)$
 by the fields $K$, $L$ and the structure $K_{\rm Fin}$
 is uniformly $\emptyset$-definable in the class $\mathcal{P}$.
\end{proposition}

\begin{proof}
Let $(B,A)\in\mathcal{P}$.
The expansion of $B$ by the ring $L$ is uniformly $\emptyset$-definable,
and both $K\subseteq L$ and
the subring 
$$
 BK = \left\{ \frac{b}{a} \;\,\colon\, b \in B, a \in A \setminus \{0\} \right\} \subseteq L
$$ 
are uniformly $\emptyset$-definable in $(B,A,L)$.
Thus 
$$
 T := \left\{ t\in B \;\colon (\forall c\in K)(t+c\notin(BK)^\times) \right\}
$$
is uniformly $\emptyset$-definable in $(B,A)$.
Consequently, also
$$
 D := \left\{ (c,s,t)\in K \times (BK \setminus \{ 0 \}) \times T : t+c \text{ divides } s \text{ in } BK \right\} 
$$ 
is uniformly $\emptyset$-definable in $(B,A,L)$.
The subring $BK \subseteq L$ is finitely generated over $K$ by (1),
and so by Noether normalisation can be written as a finite ring extension of $K[t_1, \dotsc, t_d]$, for suitably chosen algebraically independent $t_1,\dots,t_d$. 
We may take the $t_i$ to be in $B$, by rescaling them by elements of $K^\times$ if necessary.
Then all the $t_i$ are in $T$, since any non-unit in $K[t_1, \dotsc, t_d]$ cannot become a unit in the integral extension $BK$.
By (2), $d \geq 1$, so $t_1\in T$.
Now for any fixed $s$ and $t$,
Lemma~\ref{lem:inf-factors-noeth} applied to the noetherian domain $BK$ 
shows that
$$
 D_{s,t}:=\{c\in K : (c,s,t)\in D\} 
$$
lies in ${\rm Fin}(K)$.
    On the other hand, 
every $C\in{\rm Fin}(K)$ is 
among the $D_{s,t}$, for example
$C=D_{s,t_1}$ for $s = \prod_{c \in C} (t_1+c)$: clearly $C\subseteq D_{s,t_1}$,
and for $d \in K\setminus C$ the element $s \in K[t_1]$ is congruent mod $t_1+d$
to a non-zero element of $K$ in $K[t_1]$,
so that a fortiori the same holds in $BK$, and so $s$ cannot be divisible by
$t_1 + d$ in $BK$.
We can therefore interpret ${\rm Fin}(K)$ as $(BK \setminus \{ 0 \}) \times T$ modulo the uniformly $\emptyset$-definable equivalence relation $(s,t)\sim(s',t')\Leftrightarrow D_{s,t}=D_{s',t'}$, and so
the expansion of $(B,A,L)$ by $K_{\rm Fin}$ 
is uniformly $\emptyset$-definable.
\end{proof}

\begin{remark}
The proof idea of Proposition \ref{prop:alg-to-Kfin} has its roots in R.~Robinson's work \cite[Section~2]{RRobinson}, 
which gives a definition of the subset $\mathbb{N}$ in various polynomial rings, like polynomial rings over fields of characteristic zero, or over $\mathbb{Z}_p$, cf.~\cite[Proposition 3.6]{JensenLenzing}. 
The thesis \cite[Section 5.1]{Aaron_diss} uses the idea to first define orbits under definable functions, and then goes on to define $\mathbb{N}$ and $\mathbb{Z}$ in case ${\rm char}(A)=0$, with $\mathbb{N}$ being the orbit of $0$ under the definable function $x\mapsto x+1$.
We too could use $K_{\rm Fin}$ to define $\mathbb{N}$ or the subring $\mathbb{Z}$ in case ${\rm char}(A)=0$, but we instead use $K_{\rm Fin}$ as our basic structure with which we show bi-interpretability in the next section.
\end{remark}

Next we define finite sequences from finite sets.
As usual, we denote by $K^{<\omega}$ the set of finite sequences from $K$.

\begin{proposition}[Bauval]\label{prop:interpret_in_Fin}
In the class of infinite fields $K$,
the following expansions of $K_{\rm Fin}$
are uniformly $\emptyset$-definable:
\begin{enumerate}[\rm(a)]
    \item $(K_{\rm Fin},{\rm Fin}(K^n),\epsilon^n)$, for each $n\in\mathbb{N}$, where
$\epsilon^n(\underline{a},D)\Leftrightarrow \underline{a}\in D$, for $\underline{a}\in K^n$ and $D\in{\rm Fin}(K^n)$.
\item $(K_{\rm Fin},\underline{\mathbb{N}})$, where $\underline{\mathbb{N}}:=(\mathbb{N},+,\cdot)$.
\item $(K_{\rm Fin},\underline{\mathbb{N}},K^{<\omega},\Pi)$
  where $\Pi(a,(a_0,\dots,a_l),i)\Leftrightarrow i\leq l\wedge a_i=a$, for $a\in K$, $(a_0,\dots,a_l)\in K^{<\omega}$, $i\in\mathbb{N}$.
\end{enumerate}
\end{proposition}

\begin{proof}
(a): Definability of the expansion
  $(K_{\mathrm{Fin}},\mathrm{Fin}(K^n),\epsilon^n)$ in $K_{\rm Fin}$ is \cite[Remark~3.5]{BG}
  (in their terminology, $\mathrm{Fin}(K^n)$ is internal to $K_{\mathrm{Fin}}$).
  Inspection of the proofs confirms that this is a uniform $\emptyset$-definition.

(b): 
Following \cite[Proposition 3.3(3)]{BG},
one can interpret $\mathbb{N}$ as ${\rm Fin}(K)$ modulo bijections, whose graphs themselves form a subset of ${\rm Fin}(K^2)$ uniformly $\emptyset$-definable in $(K_{\rm Fin},{\rm Fin}(K^2),\epsilon^2)$.
Addition on $\mathbb{N}$ is definable in $(K_{\rm Fin},{\rm Fin}(K^2),\epsilon^2)$ via disjoint union, and multiplication on $\mathbb{N}$ is definable in 
$(K_{\rm Fin},{\rm Fin}(K^3),\epsilon^3)$
via cartesian products.
By (a), all of this is uniformly $\emptyset$-definable in $K_{\rm Fin}$.

(c): We can view a finite sequence as a triple $(I,<,f)$ where $I$ is a finite subset of $K$, $<$ is a total order on $I$, and $f\colon I\rightarrow K$ is a map. The set of such triples 
can be viewed as a subset of
${\rm Fin}(K)\times{\rm Fin}(K^2)\times{\rm Fin}(K^2)$
and is uniformly $\emptyset$-definable in
$(K_{\rm Fin},{\rm Fin}(K^2),\epsilon^2)$.
Also the equivalence relation $(I,<,f)\sim(I',<',f')$ which says that there exists a bijection $g\colon I\rightarrow I'$ compatible with $<$ and $<'$ and such that $f=f'\circ g$ is uniformly $\emptyset$-definable.
By (a), this shows that the expansion $(K_{\rm Fin},K^{<\omega})$ of $K_{\rm Fin}$ is uniformly $\emptyset$-definable.
To define $\Pi$, we can use the interpretation of $\mathbb{N}$ as ${\rm Fin}(K)$ modulo bijections from (b): $\Pi(a,(a_0,\dots,a_l),i)$ holds if there is a triple $(I,<,f)$ representing $(a_0,\dots,a_l)$, and $J\in{\rm Fin}(K)$ representing $i$, such that $J$ is a proper initial segment of $I$, and $f$ evaluated at the $<$-smallest element of $I \setminus J$ is $a$.
\end{proof}

\begin{remark}\label{rem:bauval}
  Proposition \ref{prop:interpret_in_Fin} is contained (in slightly greater generality for the class of infinite domains)
  in \cite[Chapter~II]{Bauval}.
  Indeed, it is shown there (see in particular the conclusion in \cite[Subsection~II.3.5]{Bauval})
  that for infinite fields $K$,
  the structure $K_{\mathrm{Fin}}$ (there called $\mathrm{Pf}(K)$)
  uniformly $\emptyset$-interprets $(K, \underline{\mathbb{N}}, K^{<\omega},\Pi)$
  (or rather a certain definable expansion thereof, called $\mathrm{Sf}'(M)$).
  Inspection of the proofs shows that this interpretation is trivial on the $K$-sort,
  so that in fact we obtain $(K_{\mathrm{Fin}}, \underline{\mathbb{N}}, K^{<\omega},\Pi)$ as a uniformly $\emptyset$-definable expansion
  of $K_{\mathrm{Fin}}$.
  This yields part (c) of Proposition~\ref{prop:interpret_in_Fin}, and the other parts easily follow.
  For our later purposes, the fact that we have definable expansions rather than merely interpretations
  is crucial.
  We give the separate proof above since it is considerably shorter
  (even including the necessary material from \cite{BG})
  and conceptually simpler than Bauval's more general one.
\end{remark}

\section{Obtaining bi-interpretations}
\label{sec:biint}

\noindent
Our goal in this section is to obtain bi-interpretations between certain pairs $(B,A)$ of integral domains and the structure $(K_{\rm Fin},A)$, for $K={\rm Frac}(A)$.

\begin{remark}\label{rem:cf-literature}
  This is related to a variety of other results in the literature as follows.
  It follows from the results of \cite{Bauval} that for an infinite field $K$ and any $n > 0$,
  $K_{\mathrm{Fin}}$ (there denoted $\mathrm{Pf}(K)$) interprets $K[X_1, \dotsc, X_n]$ and vice versa.
  More generally, instead of $K[X_1, \dotsc, X_n]$, one may take the monoid ring $K[G]$
  for many (commutative, orderable) monoids $G$.
  However, the issue of whether these interpretations form bi-interpretations is not discussed.

  The preprint \cite{MyasnikovNikolaev} gives some related results in terms of the so-called list
  superstructure $\mathbb{S}(K,\mathbb{N})$ as opposed to $K_{\mathrm{Fin}}$, but these are bi-interpretable.
  It is shown in \cite[Theorem~4.1, Theorem~5.1]{MyasnikovNikolaev} that for infinite $K$, the rings $K[X]$ and $K[X, X^{-1}]$
  are bi-interpretable
  with $\mathbb{S}(K,\mathbb{N})$ (and therefore with $K_{\mathrm{Fin}}$),
  with the case of $K[X,X^{-1}]$ already being discussed in \cite[Theorem~7]{KMgroup},
  and it is sketched how this also works for several variables.
  For the case of polynomials, it is claimed that this result goes back to \cite{KharlampovichMyasnikov},
  but there bi-interpretability only seems to be considered for free algebras in non-commuting variables
  (as opposed to polynomial rings in commuting variables).

  None of these papers treat finitely generated $K$-algebras describing affine varieties
  which are not birational to affine space.
  General finitely generated algebras (albeit not over infinite fields) are of course treated in \cite{AKNS},
  which is our closest inspiration.
\end{remark}

\begin{lemma}\label{lem:Kfin-interprets-algebras}
Let $A\subseteq B$ be a finitely presented extension of infinite integral domains, and let $K:=\Frac(A)$.    Then the expansion of
  $(K_{\rm Fin},A)$ by the ring $B\supseteq A$ is definable. 
\end{lemma}

\begin{proof}
  Passage to quotients is clear, so it suffices to show that for arbitrary $n$,
  the expansion of $(K_{\mathrm{Fin}}, A)$ by the polynomial ring $A[X_1, \dotsc, X_n]$ is definable.
  It is clear how to do this in $(K_{\mathrm{Fin}}, \underline{\mathbb{N}}, K^{<\omega},\Pi,A)$,
  and we can work in this expansion by Proposition \ref{prop:interpret_in_Fin}.
\end{proof}

In the situation of Proposition \ref{prop:alg-to-Kfin} with $A\subseteq B$ finitely presented,
we therefore have an interpretation of $(B,A)$ in $(K_{\mathrm{Fin}},A)$
and an interpretation of $(K_{\mathrm{Fin}},A)$ in $(B,A)$.
We want this to be a bi-interpretation.
Definability of the homotopy on $(K_{\mathrm{Fin}},A)$ is not a problem.
Definability of the homotopy on $(B,A)$ is harder; we pursue this now,
loosely based on \cite[proof of Theorem~3.1]{AKNS}.

Given elements $r_1, \dotsc, r_n$ of a ring $R$, in the following we write
$(r_1, \dotsc, r_n)_R$ for the ideal of $R$ generated by the $r_i$ when we wish to stress the ring $R$.

\begin{lemma}\label{lem:alg-crit-equality}
Let $A\subseteq B$ be a finitely generated extension of infinite integral domains, and let $K:=\Frac(A)$. 
  Let $t_1, \dotsc, t_n \in B$ be algebraically independent (say in $BK$) over $K$,
  and let $s_1, \dotsc, s_m \in B$ 
  generate $BK$ as a $K[t_1, \dotsc, t_n]$-module.
 Then two elements $f, f' \in B$ are equal if and only if
  \begin{multline*} \forall x_1, \dotsc, x_n, y_1, \dotsc, y_m \in K \; \Big(f - (y_1 s_1 + \dotsb + y_m s_m) \in (t_1-x_1, \dotsc, t_n-x_n)_{BK} \iff \\ f' - (y_1 s_1 + \dotsb + y_m s_m) \in (t_1-x_1, \dotsc, t_n-x_n)_{BK} \Big).
  \end{multline*}
\end{lemma}

\begin{proof}
  Obviously $f=f'$ is sufficient for the condition to hold.
  Therefore let us suppose $f \neq f'$.
  Since the ring extension $K[t_1, \dotsc, t_n]\subseteq BK$ is finite,
  the non-zero ideal $(f-f')$ in $BK$ contains a non-zero element $g \in K[t_1, \dotsc, t_n]$
  \cite[Lemma~4.16]{Eisenbud}.
  Since $A$ is infinite, there exist $x_1, \dotsc, x_n \in K$ with $g(x_1, \dotsc, x_n) \neq 0$.
  The ideal $(t_1-x_1,\dotsc,t_n-x_n,g)$ of $K[t_1,\dotsc,t_n]$ contains $1$,
  and a fortiori the same holds for $(t_1-x_1,\dotsc,t_n-x_n,f-f')_{BK}$.
  We deduce that $f-f' \not\in I:=(t_1-x_1,\dotsc,t_n-x_n)_{BK}$,
  since the latter is a proper ideal \cite[Proposition~4.15]{Eisenbud}.
 As the $K$-vector space $BK/I$ is generated by the images of the $s_i$,
  we can find $y_1, \dotsc, y_m \in K$ with $f - (y_1 s_1 + \dotsb + y_m s_m) \in I$,
  so since $f-f'\notin I$,
  we deduce $f' - (y_1 s_1 + \dotsb + y_m s_m) \not\in I$.
\end{proof}

\begin{proposition}\label{prop:homotopy-definable}
Let $A\subseteq B$ be a finitely generated extension of infinite integral domains.
Let 
$\mathbb{B}$ be an expansion of $(B,A)$ without new sorts,
let $\Gamma$ be a self-interpretation of $\mathbb{B}$, and let $h\colon \mathbb{B}\isoto\Gamma(\mathbb{B})$ be the corresponding isomorphism.
If $h|_A$ is definable in $\mathbb{B}$, then $h$ is definable in $\mathbb{B}$,
i.e.~$\Gamma$ is homotopic to the identity.
\end{proposition}

\begin{proof}
  Let $K = \Frac(A)$.
  Applying Noether normalisation to the finitely generated $K$-algebra $BK$
  yields algebraically independent elements $t_1, \dotsc, t_n \in BK$ such that the extension $K[t_1, \dotsc, t_n]\subseteq BK$ is finite,
  say generated as module by $s_1, \dotsc, s_m \in BK$.
  Multiplying by elements of $K^\times$, we may as well suppose that the $t_i$ and $s_j$ lie in $B$.

  The isomorphism $h$ (or more precisely
  the ring-isomorphism $B\isoto B':=\Gamma(\mathbb{B})|_{\Lring}$) extends uniquely to an isomorphism between the localisation $BK$ of $B$ with respect to the multiplicative set $A \setminus \{0\}$ and the localisation $h(A \setminus \{0\})^{-1}B'$.
  For $f \in B$, $f' \in B'$, by Lemma~\ref{lem:alg-crit-equality} we have $h(f) = f'$ if and only if
  for all $x_1, \dotsc, x_n, y_1, \dotsc, y_m\in K$,
  \begin{multline*} 
  f - (y_1 s_1 + \dotsb + y_m s_m) \in (t_1-x_1, \dotsc, t_n-x_n)_{BK} \iff \\ f' - (h(y_1) h(s_1) + \dotsb + h(y_m) h(s_m)) \in (h(t_1)-h(x_1), \dotsc, h(t_n)-h(x_n))_{h(A \setminus \{0\})^{-1}B'} .
  \end{multline*}
  Since the restriction of $h$ to $A$ is definable in $\mathbb{B}$, this is a definable condition on $f$ and $f'$.
  In other words, the graph of $h$ is definable in $\mathbb{B}$, as desired.
\end{proof}

\begin{corollary}\label{cor:obtain_biinterpretation}
Let $A\subseteq B$ be a finitely generated extension of infinite integral domains
and let $K={\rm Frac}(A)$.
  If the expansion
  of $(K_{\mathrm{Fin}}, A)$ by 
  the ring $B\supseteq A$ is definable,
  and the
  expansion
  of $(B,A)$ by 
  the ring $K\supseteq A$ and the structure
  $K_{\rm Fin}$ is definable,
  then 
  the resulting interpretations $\Delta$ of
  $(B,A)$ in $(K_{\rm Fin},A)$
  and $\Gamma$ of $(K_{\rm Fin},A)$ in $(B,A)$
  form a bi-interpretation.
\end{corollary}

\begin{proof}
Let
$g \colon \Delta(K_{\mathrm{Fin}},A) \isoto (B,A)$ be the isomorphism associated to $\Delta$.
Since $\Delta$ is obtained from a definable expansion, the map from $A$ to the $A$-sort of $\Delta(K_{\mathrm{Fin}},A)$ given by restriction of $g^{-1}$ is the identity.
Similarly, let 
$f \colon \Gamma(B,A) \isoto (K_{\mathrm{Fin}},A)$ be the isomorphism associated to $\Gamma$.
The map from $A$ to the $A$-sort of $\Gamma(B,A)$ obtained as the restriction of $f^{-1}$ is again the identity.

Then $\Gamma \circ \Delta$ is a self-interpretation of $(K_{\mathrm{Fin}},A)$.
Let $h \colon \Gamma(\Delta(K_{\mathrm{Fin}},A)) \isoto (K_{\mathrm{Fin}},A)$ be the associated isomorphism.
By the above, the restriction of $h$ to the $A$-sort is also the identity.
This means that $h$ itself is definable, given that elements of $K$ are quotients of elements of $A$
and finite subsets of $K$ are determined by their elements via $\epsilon$.

Composing in the other direction, $\Delta \circ \Gamma$ is a self-interpretation of $(B,A)$
such that, for the associated isomorphism $h' \colon (B,A) \isoto \Delta(\Gamma(B,A))$,
the restriction to the $A$-sort is the identity.
By Proposition~\ref{prop:homotopy-definable},
it follows that $h'$ itself is definable in $(B,A)$.
The definability of $h$ and $h'$ together yield that $\Delta$ and $\Gamma$ form a bi-interpretation.
\end{proof}

Together with Proposition \ref{prop:alg-to-Kfin},
we now obtain the general bi-interpretability result mentioned in the introduction:

\begin{proof}[Proof of Theorem \ref{thm:intro_biinterpretation}]
By Lemma \ref{lem:Kfin-interprets-algebras},
the expansion of $(K_{\rm Fin},A)$ by $B$ is definable,
and by Proposition~\ref{prop:alg-to-Kfin},
the expansion of $(B,A)$ by $K_{\rm Fin}$ is definable.
By Corollary~\ref{cor:obtain_biinterpretation},
the corresponding interpretations form a bi-interpretation of $(B,A)$ and $(K_{\rm Fin},A)$.
\end{proof}

\section{Quasi-finite axiomatisability for pairs of integral domains}\label{sec:qfa_pairs}

\noindent
We first develop an abstract criterion for axiomatising a structure up to isomorphism within some class
by a single sentence with parameters.
This is inspired by \cite[Theorem~7.14]{Nies2}, where the situation of a finitely generated structure
in a finite language is considered,
under the hypothesis that the structure is bi-interpretable with the ring $\mathbb{Z}$.

\begin{situation}\label{sit:biint-qfa}
  Let $\L$, $\L'$ be multi-sorted languages, with $\L$ finite.
  Let $s$ and $s'$ be distinguished sorts of $\L$ and $\L'$, respectively.
  Let $\Gamma$ be an interpretation of the language $\L'$ in the language $\L$.
  Let $\mathcal{C}$ be a class of $\L$-structures $N$ satisfying $\mathrm{Admis}(\Gamma)$
  such that there are uniformly $\emptyset$-definable bijections $F_N \colon N_s \to \Gamma(N)_{s'}$.

  Let $M$ be an $\L'$-structure with $M = \operatorname{dcl}_{\L'}(M_{s'})$.
  Let $\L_M$ be the expansion of $\L$ given by adding a constant symbol of sort $s$
  for every element of $M_{s'}$.
  For every pair of an $\L$-structure $N \in \mathcal{C}$ and an isomorphism $f \colon \Gamma(N) \isoto M$,
  we can expand $N$ to an $\L_M$-structure $N_f$
  by interpreting the constant symbol for $m \in M_{s'}$ as $F_N^{-1}(f^{-1}(m))$.
  Let $\mathcal{C}_M$ be the class of all $\L_M$-structures $N_f$ obtained in this way.
\end{situation}

Note that the class $\mathcal{C}_M$ may be viewed as consisting of pairs $(N,f)$
of a structure $N \in \mathcal{C}$ and an isomorphism $f \colon \Gamma(N) \isoto M$.
Indeed, $N_f$ recovers both $N$ (as its $\L$-reduct)
and the isomorphism $f$, since $f$ is completely
determined by its restriction to $\Gamma(N)_{s'} \isoto M_{s'}$
because of the hypothesis $M = \operatorname{dcl}_{\L'}(M_{s'})$.

\begin{lemma}\label{lem:biint-implies-qfa}
  In Situation~\ref{sit:biint-qfa},
  suppose that $\check{N}_{\check{f}} \in \mathcal{C}_M$ is such that the interpretation of $M$ in $\check{N}$
  obtained through $\Gamma$ and $\check{f} \colon \Gamma(\check{N}) \isoto M$ is part of a bi-interpretation.
  Then there exists an $\L_M$-sentence $\chi$ such that a structure in $\mathcal{C}_M$
  satisfies $\chi$ if and only if it is isomorphic to $\check{N}_{\check{f}}$.
\end{lemma}
\begin{proof}
  Let $\L'_M$ be the expansion of $\L'$ by a constant of sort $s'$ for each element of $M_{s'}$.
  Then $M$ is naturally an $\L'_M$-structure in which each element is $\emptyset$-definable,
  as $M = \operatorname{dcl}_{\L'}(M_{s'})$.
  We have an interpretation of the $\L$-structure $\check{N}$ in $M$ that 
  forms a bi-interpretation with $\Gamma$.
  We may see this as a parameter-free interpretation in the language $\L'_M$,
  and denote it by $\Delta$.
  Let $g \colon \Delta(M) \isoto \check{N}$ be the associated $\L$-isomorphism.
  We make $\Delta(M)$ an $\L_M$-structure in such a way as to make $g$ an $\L_M$-isomorphism
  of $\Delta(M)$ with $\check{N}_{\check{f}}$.
  This means that the constant in $\Delta(M)_s$ associated to $m \in M_{s'}$
  is $h(m) := g^{-1}(F_{\check{N}}^{-1}(\check{f}^{-1}(m)))$.
  The bijection $h \colon M_{s'} \to \Delta(M)_s$ is $\L'_M$-definable in $M$:
indeed,
$$
 h^{-1} = \check{f} \circ F_{\check{N}} \circ g|_s = \check{f} \circ \Gamma(g)|_{s'} \circ F_{\Delta(M)},
$$
where $\Gamma(g)\colon \Gamma(\Delta(M))\isoto \Gamma(\check{N})$ denotes the map induced by $g$ via $\Gamma$,
and $\check{f} \circ \Gamma(g)$
  is $\L'_M$-definable as one of the homotopies of the bi-interpretation.
  Since every element of $M$ is $\emptyset$-$\L'_M$-definable,
  $h$ is $\emptyset$-$\L'_M$-definable.

  For each $N_f \in \mathcal{C}_M$, the isomorphism $f \colon \Gamma(N) \isoto M$ gives a way of seeing $\Gamma(N)$
  as an $\L'_M$-structure,
  and the $\L_M$-structure on $N_f$ precisely means that we can see $\Gamma$ as an interpretation
  of this $\L'_M$-structure in $N_f$.
  We shall henceforth write $\Gamma(N_f)$ with this $\L'_M$-structure in mind.
  The same $\L'_M$-formula 
  that defines the bijection $h$ above
  now defines a bijection
  $h \colon \Gamma(N_f)_{s'} \to \Delta(\Gamma(N_f))_s$.
  We declare an $\L_M$-structure on $\Delta(\Gamma(N_f))$ (which is a priori an $\L$-structure)
  through the bijections $\Delta(\Gamma(N_f))_s \to \Gamma(N_f)_{s'} \to M_{s'}$ given by $h^{-1}$ and $f$.
  Then we have $\L_M$-isomorphisms
  \begin{equation} 
  \Delta(\Gamma(N_f)) \isoto \Delta(M) \isoto \check{N}_{\check{f}} \label{eqn:fund-isos} 
  \end{equation}
  given by $\Delta(f)$ and $g$,
  where $\Delta(f)$ preserves the $\L_M$-structure since $f$ preserves the $\emptyset$-definable map $h$.
  
  For $N_f = \check{N}_{\check{f}}$, this $\L_M$-isomorphism is in fact definable,
  since it is one of the homotopies of the bi-interpretation.
  Thus there exist finitely many parameters $\underline{c}$ in suitable sorts of $\check{N}$,
  and formulas $\eta_r(x, \underline{y}, \underline{z})$ indexed by the finitely many sorts $r$ of $\L$,
  such that the $\eta_r(x, \underline{y}, \underline{c})$ together define the graphs (in the various sorts) of the
  inverse isomorphism $\check{N}_{\check{f}}\isoto \Delta(\Gamma(\check{N}_{\check{f}}))$.

  Now we build the $\L_M$-sentence $\chi$ so that, for arbitrary $N_f \in \mathcal{C}_M$,
  $N_f \models \chi$ asserts that there exists $\underline{z}$ in $N$
  such that the $\eta_r$ with these parameters define an $\L_M$-isomorphism $N_f \to \Delta(\Gamma(N_f))$.
  The crux is that, although $\L_M$ might have infinitely many symbols, this is a definable condition.
  Indeed, since $\L$ is finite, we can assert that given formulas with parameters define an $\L$-isomorphism.
  For it to additionally be an $\L_M$-isomorphism means that for each $m \in M_{s'}$,
  the element $F_N^{-1}(f^{-1}(m)) \in (N_f)_s$
  is mapped to $h(f^{-1}(m)) \in \Delta(\Gamma(N_f))_s$
  (by the definition of the $\L_M$-structures on $N_f$ and $\Delta(\Gamma(N_f))$, respectively).
  Equivalently, for each $x \in f^{-1}(M_{s'}) = \Gamma(N_f)_{s'}$,
  the element $F_N^{-1}(x)$ must be sent to $h(x)$.
  Since both $F_N$ and $h$ are uniformly definable, this is expressible by a single formula.
  By the $\L_M$-isomorphisms \eqref{eqn:fund-isos}, $\chi$ is as desired.
\end{proof}

\begin{remark}
  Based on the terminology of \cite[Definition~7.1]{Nies2},
  we might phrase the conclusion of Lemma~\ref{lem:biint-implies-qfa} as
  saying that the $\L_M$-structure $\check{N}_{\check{f}}$ is \emph{quasi-finitely axiomatisable}
  within the class $\mathcal{C}_M$;
  however, note that loc.\ cit.\ only uses this terminology for finite languages
  and with the ambient class consisting of all finitely generated structures,
  neither of which is generally the case for us.
  In addition,
  we need a slightly stronger property, not merely forcing an arbitrary
  isomorphism of structures, but one fixing the image of finitely many given elements.
  This prompts the following definition, based on \cite[Subsection~2.9]{AKNS}.
\end{remark}

\begin{definition}\label{def:QFA}
  Let $\L$ be a language, $\mathcal{C}$ a class of $\L$-structures,
  and $M \in \mathcal{C}$.
  A \emph{QFA formula} for $M$ with respect to finitely many elements $a_1, \dotsc, a_n$ of $M$
  and the class $\mathcal{C}$ is an $\L$-formula $\varphi(x_1, \dotsc, x_n)$
  (where the sorts of the free variables match the sorts of the $a_i$)
  such that for every $M' \in \mathcal{C}$ and elements $b_1, \dotsc, b_n$ of $M'$
  (where the sorts of the $b_i$ match the sorts of the $a_i$)
  we have $M' \models \varphi(b_1, \dotsc, b_n)$ if and only if there exists an $\L$-isomorphism
  $f\colon M \isoto M'$ 
  with $f(a_i)=b_i$ for every $i$.
  We say that $M$ \emph{admits QFA formulas with respect to the class $\mathcal{C}$}
  if, for every tuple of finitely many elements $a_1, \dotsc, a_n$ of $M$,
  there is a QFA formula for $M$ with respect to the $a_i$ and the class $\mathcal{C}$.
  We say that the class $\mathcal{C}$ admits QFA formulas (in $\L$)
  if every $M\in\mathcal{C}$ admits QFA formulas with respect to $\mathcal{C}$.
\end{definition}

\begin{remark}\label{rem:QFA}
The most interesting case is where $\mathcal{C}$ is a class of finitely generated $\L$-structures.
In this case, to verify that $M\in\mathcal{C}$ admits QFA formulas with respect to $\mathcal{C}$,
it suffices to check that there exists a QFA formula for any single tuple of generators $a_1, \dotsc, a_n$ of $M$;
indeed, the proof of \cite[Lemma~2.27]{AKNS} transfers verbatim.
\end{remark}

Based on this definition, we now have the following self-strengthening of Lemma~\ref{lem:biint-implies-qfa}.
\begin{lemma}\label{lem:biint-implies-qfa-constants}
  Under the conditions and notation of Lemma~\ref{lem:biint-implies-qfa},
  the $\L_M$-structure $\check{N}_{\check{f}}$ admits QFA formulas with respect to the class $\mathcal{C}_M$.
\end{lemma}
\begin{proof}
  Let $a_1, \dotsc, a_n$ in $\check{N}$.
  Expand the language $\L$ by $n$ constant symbols of the appropriate sorts,
  yielding a language $\widetilde{\L}$.
  Let $\widetilde{\mathcal{C}}$ be the class of $\widetilde{\L}$-structures whose $\L$-reduct lies in $\mathcal{C}$.

  The hypotheses on $\L$, $\L'$, $\mathcal{C}$, $M$, $\check{N}_{\check{f}}$ now transfer to
  $\widetilde{\L}$, $\L'$, $\widetilde{\mathcal{C}}$, $M$, $(\check{N}_{\check{f}}, a_1, \dotsc, a_n)$,
  as the bi-interpretation between $M$ and $\check{N}$ automatically
  extends to a bi-interpretation between $M$ and $(\check{N}, a_1, \dotsc, a_n)$,
  since parameters are allowed throughout.
  Applying Lemma~\ref{lem:biint-implies-qfa} now yields
  that $(\check{N}_{\check{f}}, a_1, \dotsc, a_n)$ is axiomatised by an $\widetilde{\L}_M$-sentence $\chi$
  within $\widetilde{\mathcal{C}}_M$,
  up to isomorphism of $\widetilde{\L}_M$-struc\-tures.
  Viewing this $\chi$ as an $\L_M$-formula with $n$ free variables
  yields the claim.
\end{proof}

We now apply this to obtain QFA formulas for pairs of integral domains.
\begin{theorem}\label{thm:qfa-pairs-domains}
  Let $A$ be an infinite integral domain,
  and let $\mathcal{C}_A$ be the class of pairs $(B,A)$,
  where $B \supseteq A$ is an integral domain finitely generated over $A$ with $\Frac(B)/\Frac(A)$ transcendental,
  considered as structures in the language of pairs of rings with constants from $A$.
  Then every $(B,A) \in \mathcal{C}_A$ with $B$ finitely presented over $A$ admits QFA formulas with respect to $\mathcal{C}_A$.
\end{theorem}
\begin{proof}
  Let $K = \Frac(A)$.
  We apply Lemma~\ref{lem:biint-implies-qfa-constants} with $\L$ the language of pairs of rings
  with $s$ the sort for the base ring,
  $\mathcal{C}$ the $\L$-class of pairs $\mathcal{P}$ as in Proposition~\ref{prop:alg-to-Kfin},
  $\L'$ the language of $(K_{\mathrm{Fin}},A)$ with $s'$ the sort of $A$,
  $\Gamma$ the interpretation of $\L'$ in $\L$  given as the reduct of the
  definable expansion in Proposition~\ref{prop:alg-to-Kfin},
  and each $F_N$ the identity function on the base ring sort.
  Let $M=(K_{\mathrm{Fin}},A)$.
  Note that $M = \operatorname{dcl}_{\L'}(A)$,
  since each element of $K$ can be defined as a quotient of elements of $A$,
  and an element of $\mathrm{Fin}(K)$ can be defined by listing its members in $K$.
  Given a pair $(B',A') \in \mathcal{C}$, an isomorphism $\Gamma(B',A') \isoto M$
  comes down to an isomorphism $A' \isoto A$,
  so that the $\L_M$-class $\mathcal{C}_M$ is the class of pairs in $\mathcal{C}$
  together with an identification of the base ring with $A$;
  in other words, $\mathcal{C}_M$ is $\mathcal{C}_A$.
  Now let $(B,A) \in \mathcal{C}_A$ with $B$ finitely presented over $A$,
  and view $(B,A)$ as a structure $\check{N}_{\check{f}} \in \mathcal{C}_M$;
  formally, $\check{N} = (B,A) \in \mathcal{C}$,
  and $\check{f} \colon \Gamma(\check{N}) \isoto M$ is the unique isomorphism
  which restricts to the identity map $\Gamma(\check{N})_{s'} \to M_{s'}$.The interpretation $\Gamma$ of $M=(K_{\mathrm{Fin}},A)$ in $\check{N}$ is part of a bi-interpretation,
  by Lemma \ref{lem:Kfin-interprets-algebras} and
  Corollary \ref{cor:obtain_biinterpretation}.
  Applying Lemma~\ref{lem:biint-implies-qfa-constants} in this setting,
  we see that $(B,A)$ admits QFA formulas with respect to $\mathcal{C}_A$, as was to be shown.
\end{proof}

\begin{remark}\label{rem:qfa-pairs-domains}
  Theorem~\ref{thm:qfa-pairs-domains} also holds when $A$ is finite,
  as can easily be deduced from \cite[Corollary~3.2]{AKNS}.
\end{remark}

\begin{corollary}\label{cor:qfa-pairs-domains}
  Let $K$ be an infinite field.
  Then for every integral domain $B \supseteq K$ finitely generated over $K$
  there exists a sentence $\varphi_B$ in the language of pairs of rings with constants from $K$
  such that,
  for any other integral domain $B' \supseteq K$ finitely generated over $K$
  we have $(B',K) \models \varphi_B$ if and only if $B' \cong_K B$.
\end{corollary}

\begin{proof}
If ${\rm Frac}(B)/K$ is finite, then $B={\rm Frac}(B)$, and we can let $\varphi_B$ be a sentence expressing that $B$ is a certain finite field extension of $K$.
Otherwise, we can apply Theorem \ref{thm:qfa-pairs-domains} to get a sentence $\varphi_B$, and then $\varphi_B\wedge \neg\forall x\exists y(x=0\vee xy=1)$ satisfies the claim, as exactly those $B'$ where ${\rm Frac}(B')/K$ is not transcendental are fields.
\end{proof}

\begin{remark}\label{rem:definable-honest-base-field}
If the infinite field 
$K$ is uniformly $\Lring(K)$-definable in a subclass $\mathcal{B}$ of the class $\mathcal{B}_K$ of integral domains $B$ finitely generated over $K$,
then Corollary \ref{cor:qfa-pairs-domains} immediately gives that each $B\in\mathcal{B}$ is determined up to isomorphism within the class $\mathcal{B}$ by an $\Lring(K)$-sentence.
However, for the class $\mathcal{B}=\mathcal{B}_K$ of all integral domains finitely generated over $K$,
this does not usually happen:
for instance, the field $\mathbb{Q}_p$ is not definable in any proper finite field extension,
let alone uniformly definable in all integral domains finitely generated over $\mathbb{Q}_p$.
Therefore we pursue a somewhat different approach to such results in the following section.
\end{remark}

\section{Quasi-finite axiomatizability for integral domains}\label{sec:qfa_integral}

\noindent
In this section we aim to eliminate the sort for the subring $A$ in many cases. 
We first state an abstract criterion 
and show how to use it to eliminate the sort,
then we discuss general sufficient conditions in which this criterion is satisfied,
and at the end we verify these in several concrete situations.

\begin{definition}\label{def:class_K}
Let $\mathcal{K}$ be the class of fields $K$ such that
for every finite extension $L/K$
there exists an $\L_{\mathrm{ring}}(K)$-formula $\psi_L(x)$
that satisfies the following:
For every integral domain $B \supseteq L$ finitely generated over $K$,
if $\overline{K} \cap B = L$, then $\psi_L(B)=L$,
and if $\psi_L(B)\neq L$, then $\psi_L(B)=\emptyset$.
\end{definition}

\begin{lemma}\label{lem:formula_embed}
Let $A$ be a noetherian domain and $K={\rm Frac}(A)$.
For every $b_1,\dots,b_n\in\overline{K}$ there is an $\Lring(A)$-formula $\eta_{\underline{b}}(x_1,\dots,x_n)$
such that for any ring $B'\supseteq A$ and $b_1',\dots,b_n'\in B'$, we have $B'\models\eta_{\underline{b}}(\underline{b}')$ if and only if $\underline{b}\mapsto\underline{b}'$ extends to an $A$-embedding $B:=A[\underline{b}]\rightarrow B'$.
\end{lemma}

\begin{proof}
Since $A$ is noetherian, the kernel of the evaluation map $A[X_1,\dots,X_n]\rightarrow B$, $f\mapsto f(\underline{b})$ is finitely generated, say by $g_1,\dots,g_m\in A[\underline{X}]$.
A tuple $b_1',\dots,b_n'\in B'$ satisfies $\bigwedge_{i=1}^mg_i(\underline{b}')=0$
if and only if $\underline{b}\mapsto\underline{b}'$ extends to an $A$-homomorphism $B\rightarrow B'$,
and every such homomorphism is automatically injective.
Indeed, writing $S:=A\setminus\{0\}$,
the localization map $B\rightarrow S^{-1}B$ is injective since $B$ is a domain,
and the induced map $S^{-1}B\rightarrow S^{-1}B'$ is injective as
$S^{-1}B=K(\underline{b})$ is a field and $S^{-1}B'\neq0$.
\end{proof}

\begin{proposition}\label{prop:class-K-qfa}
For every $K\in\mathcal{K}$,
the class of integral domains finitely generated over $K$
admits QFA formulas in $\Lring(K)$.
\end{proposition}
\begin{proof}
Let $B=K[b_1,\dots,b_n]$ be an integral domain finitely generated over $K$,
and let $L := \overline{K} \cap B$, a finite field extension of $K$.
By Remark \ref{rem:QFA} it suffices to give 
a QFA formula $\varphi$ with respect to the one tuple $\underline{b}$.
Let $\psi_L(x)$ be the formula associated to $L$ in the definition of the class $\mathcal{K}$.

If $B = L$, then
we can let $\varphi(\underline{x})$ be the $\Lring(K)$-formula
$$
   \eta_{\underline{b}}(\underline{x})\wedge\forall y \psi_L(y), 
$$
where $\eta_{\underline{b}}$ is the formula from Lemma~\ref{lem:formula_embed} for $A=K$.
Otherwise $\Frac(B)$ is transcendental over $K$ and $B$ is not a field.
Theorem~\ref{thm:qfa-pairs-domains} (or Remark \ref{rem:qfa-pairs-domains} if $K$ is finite) gives a formula $\varphi'$ in the language of pairs of rings with constants from $L$ such that $(B,L)\models\varphi'(\underline{b})$, and if 
$B'$ is an integral domain finitely generated over $L$ 
with ${\rm Frac}(B')$ transcendental over $L$
and $b_1',\dots,b_n'\in B'$ with
$(B',L)\models\varphi'(\underline{b}')$, then $\underline{b}\mapsto\underline{b}'$ extends to an $L$-isomorphism $B\isoto B'$.
Write $L=K(a_1,\dots,a_m)$, 
and rewrite $\varphi'(\underline{x})$ as $\theta(\underline{x},\underline{a})$ with $\theta$ a formula with constants from $K$.
Let $\varphi(\underline{x})$ be 
the $\Lring(K)$-formula
$$
 \neg\forall y\exists z(y=0\vee yz=1)
 \wedge \exists y\psi_L(y)\wedge\exists y_1,\dots,y_m (\eta_{\underline{a}}(\underline{y})\wedge \theta'(\underline{x},\underline{y}))
$$
where $\theta'$ is the $\Lring(K)$-formula obtained from $\theta$
by interpreting the subring sort as the set of elements satisfying $\psi_L$.

Now if $B'$ is any integral domain finitely generated over $K$ and $b_1',\dots,b_n'\in B'$ with $B'\models\varphi(\underline{b}')$,
then $B'$ is not a field and so ${\rm Frac}(B')$ is transcendental over $K$.
Letting $\underline{a}'$ be a tuple in $B'$ with $B' \models \eta_{\underline{a}}(\underline{a}') \wedge \theta'(\underline{b}', \underline{a}')$,
we have a $K$-embedding $\sigma\colon L\rightarrow B'$ sending $\underline{a}$ to $\underline{a}'$,
which we may use to view $B'$ as an $L$-algebra,
identifying $L$ with $\sigma(L) \subseteq B'$ and $\underline{a}$ with $\underline{a}'$.
Since $\psi_L(B') \neq \emptyset$, we have $\psi_L(B') = L$,
and so $(B',L) \models \theta(\underline{b}',\underline{a})$.
By construction of $\theta$, this gives a $K$-isomorphism $B \to B'$ with $\underline{b} \mapsto \underline{b}'$.
\end{proof}

We continue with two general sufficient criteria for a field to lie in $\mathcal{K}$. 
The first one is very simple but hard to satisfy, and in most of our examples we will verify the more complicated second one.

\begin{lemma}\label{lem:first_criterion}
Let $K$ be a field.
If there exists an $\Lring(K)$-formula $\varphi_K$
such that $\varphi_K(F)=K$ for every finitely generated field extension $F/K$,
then $K\in\mathcal{K}$.    
\end{lemma}

\begin{proof}
Let $L=K(a_1,\dots,a_n)$ be a finite extension of $K$.
Using $\eta_{\underline{a}}$ from Lemma \ref{lem:formula_embed} and $\varphi_K$ (applied to the interpreted quotient field)
we can construct an $\Lring(K)$-formula
$\psi_L$
such that for every integral domain $B$ finitely generated over $K$ we have $B\models\psi_L(x)$
if and only if there exists a $K$-embedding of $L$ into $B$,
all such $K$-embeddings have the same image, and $x$ lies in that image.
This $\psi_L$ then satisfies the condition in Definition~\ref{def:class_K}.
\end{proof}

\begin{example}\label{ex:finite}\label{ex:ACF}
Finite fields $K=\mathbb{F}_q$ satisfy the condition of Lemma \ref{lem:first_criterion} with $\varphi_K$ the formula $x^q-x=0$.
Algebraically closed fields $K$ also satisfy it, by \cite[Theorem~1.4]{PP}\footnote{There appears to be a typo in the proof of this theorem.
  In characteristic $2$, it relies on the family of curves $C_a \colon y^2 + y = x^5 + ax$,
  but a calculation reveals that contrary to what is claimed and needed, this family is isotrivial.
  However, one can instead use the family $y^2 + y = x^5 + ax^3$, which is not isotrivial.}.
\end{example}

\begin{lemma}\label{lem:crit-class-K}
Let $K$ be a field.
If both of the following two conditions hold, then $K\in\mathcal{K}$:
\begin{enumerate}
\item[(1)] There is an $\Lring(K)$-formula $\varphi_K(x)$ such that $\varphi_K(B)=B\cap\overline{K}$
  for every integral domain $B$ finitely generated over $K$.
\item[(2)] For every finite extension $L/K$ there is an $\Lring(L)$-sentence $\theta_L$ such that
  for every finite extension $L'/L$ we have $L'\models\theta_L$ if and only if $L'=L$.
\end{enumerate}
Instead of (1), it suffices to check the following:
\begin{enumerate}
\item[(1')] There is an $\Lring(K)$-formula $\varphi_K'(x)$ such that $\varphi_K'(F) = F \cap \overline{K}$
  for every finitely generated field extension $F/K$.
\end{enumerate}
If $K$ is of finite exponent of imperfection, then instead of (2) it suffices to check the following:
\begin{enumerate}
\item[(2')] For every finite extension $L/K$ there is an $\Lring(L)$-sentence $\theta_L'$ such that
  for every finite \emph{separable} extension $L'/L$ we have $L'\models\theta_L'$ if and only if $L'=L$.
\end{enumerate}
\end{lemma}

\begin{proof}
  Suppose that (1) and (2) hold,
  and let $L=K(a_1,\dots,a_n)$ be a finite extension of $K$.
  Write the $\Lring(L)$-sentence $\theta_L$ as $\theta(\underline{a})$ for an $\Lring(K)$-formula $\theta$. Then
  $$
   \varphi_K(x)\wedge\exists y_1,\dots,y_n( \eta_{\underline{a}}(\underline{y})\wedge \theta^{\varphi_K}(\underline{y})),
  $$
  where 
  $\eta_{\underline{a}}$ is the formula from Lemma \ref{lem:formula_embed} and
  $\theta^{\varphi_K}$ is the relativization of $\theta$ to $\varphi_K$,
  satisfies the condition for $\psi_L$ in Definition~\ref{def:class_K}
  for any integral domain $B \supseteq L$ finitely generated over $K$.
  Indeed, if $B\cap\overline{K}=L$, then $\varphi_K(B)=L$, and $\underline{y}=\underline{a}$ satisfies the second conjunct, thus $\psi_L(B)=L$.
  And if $\psi_L(B)\neq\emptyset$, then there exist $b_1,\dots,b_n\in B$ with $B\models\eta_{\underline{a}}(\underline{b})\wedge\theta^{\varphi_K}(\underline{b})$,
  hence there is a $K$-embedding $\sigma\colon L\rightarrow B$ such that
  $B\cap\overline{K}\models\theta(\sigma(\underline{a}))$,
  but $\theta(\sigma(\underline{a}))$ satisfies (2) for the finite extension $\sigma(L)/K$, thus $B\cap\overline{K}=\sigma(L)$, which for degree reasons implies $\sigma(L)=L$
  and $B\cap\overline{K}=L$. By the first part, this gives $\psi_L(B)=L$.

  Condition (1') implies (1) since we may construct $\varphi_K$ so that $\varphi_K(B) = \varphi_K'(\Frac(B)) \cap B$
  for every integral domain $B$ finitely generated over $K$,
  using the uniform $\emptyset$-interpretation of $\Frac(B)$ in $B$.
  Suppose now that $K$ has finite exponent of imperfection.
  We show that (2') implies (2).
  In characteristic $0$, conditions (2') and (2) are identical, so suppose $K$ has characteristic $p>0$,
  and $[K : K^p] = p^d$ for some finite $d$.
  Let $L/K$ be a finite extension.
  Then $[L : L^p] = p^d$, and so we may choose $\beta_1, \dotsc, \beta_d \in L$ forming an absolute $p$-basis of $L$.
  Let $\theta_L'$ be an $\Lring(L)$-sentence as in (2').
  We build an $\Lring(L)$-sentence $\theta_L$ expressing that
  \[ \theta_L' \wedge (\text{$\beta_1, \dotsc, \beta_d$ are $p$-independent}).\]
  (It is clear how to express the second conjunct as an $\Lring(L)$-formula.)
  Then certainly $L \models \theta_L$ by construction.
  If $L'/L$ is a finite extension with $L' \models \theta_L$,
  then $L'/L$ must be separable since the $\beta_i$ are to be $p$-independent.
  Now $L' \models \theta_L'$ forces $L' = L$.
  This shows that in the case of finite exponent of imperfection, (2') implies (2).
\end{proof}

\begin{example}\label{ex:ACF_RCF_SCF}
Algebraically closed fields, real closed fields, and separably closed fields with finite exponent of imperfection satisfy conditions (1') and (2') of Lemma \ref{lem:crit-class-K}.
Indeed, all the fields $K$ under consideration are large fields, and so a formula $\varphi_K$ as in (1') is afforded by \cite[Theorem~1.4]{PP}.
Separably closed fields with finite exponent of imperfection (including algebraically closed fields) admit no finite separable proper extensions, and so condition (2') is trivial, which only leaves to verify condition (2') for $K$ a real closed field.
The only finite extensions $L/K$ possible are the algebraic closure $L = K(\sqrt{-1})$,
for which existence of $\theta_L'$ is trivial as above,
and $L=K$ itself,  for which we may take $\forall x (x^2 + 1 \neq 0)$ as the sentence~$\theta_L'$.
\end{example}

\begin{proposition}\label{prop:fg_classK}
  Finitely generated fields lie in $\mathcal{K}$.
\end{proposition}
\begin{proof}
  Let $K$ be a finitely generated field.
  We use the criterion of Lemma~\ref{lem:crit-class-K}, checking its conditions (1') and (2).
  Let $t_1, \dotsc, t_d \in K$ form a transcendence basis of $K$ over the prime field.
  By \cite[Theorem~1.4]{Poonen}, there exists an $\Lring(K)$-formula $\varphi_K(x)$
  such that, for every finitely generated field extension $F/K$ and every $x \in F$,
  we have $F \models \varphi_K(x)$ if and only if $t_1, \dotsc, t_d, x$ are algebraically dependent over the prime field,
  i.e.\ if and only if $x$ is in the relative algebraic closure of $K$.
  This verifies (1').

  For (2), let $L/K$ be a finite extension.
  If $L$ is finite, then condition (2) is trivial,
  since $L$ is characterised among its finite extensions by its cardinality,
  so suppose $L$ is infinite.
  Then by \cite[Theorem~1.2]{DP}, the rings $L$ and $\mathbb{Z}$ are bi-interpretable.\footnote{In the case of characteristic $2$, \cite[Theorem~1.2]{DP} as stated is conditional
    on resolution of singularities above $\mathbb{F}_2$, but this has since been proven \cite{Resolution}.}
  Let $a_1, \dotsc, a_n$ be generators of $L$ over the prime field.
  Temporarily work in the language $\L$ given by expanding $\Lring$ with a unary function symbol $\cdot^{-1}$.
  We interpret fields as $\L$-structures by setting $0^{-1} = 0$ and $x^{-1}$ the usual multiplicative inverse for $x \neq 0$.
  Note that this $\L$-structure on fields is a uniformly $\emptyset$-definable expansion of the $\Lring$-structure.
  Now every finitely generated field is a finitely generated $\L$-structure.
  Due to the bi-interpretability of $L$ with $\mathbb{Z}$, by \cite[Proposition~2.28]{AKNS}
  (after \cite[Theorem~7.14]{Nies2}) 
  there exists an $\L$-formula $\chi(x_1, \dotsc, x_n)$ such that, for every finitely generated $F/L$,
  we have $F \models \chi(a_1, \dotsc, a_n)$ if and only if there exists a field isomorphism between $F$ and $L$
  fixing the $a_i$.
  However, since the $a_i$ were chosen as generators of $L$, this forces $F=L$.
  This yields an $\L(L)$-formula characterising $L$ among its finite extensions.
  We may rewrite this to obtain an $\Lring(L)$-formula $\theta_L$ as desired for condition (2).\footnote{It is worth noting the subtlety that $L$ may well have proper finite extensions isomorphic to $L$,
    and so the weak quasi-finite axiomatisability property of \cite[Theorem~1.1]{DP} is insufficient
    to establish (2).
    This is why we choose the route via \cite[Proposition~2.28]{AKNS}.}
\end{proof}

\begin{proposition}\label{prop:dvf-class-K}
  Let $K$ be a field carrying a defectless henselian discrete valuation $v$ with residue field $Kv \in \mathcal{K}$.
  Then $K \in \mathcal{K}$.
\end{proposition}
\begin{proof}
  We check conditions (1') and (2) from Lemma~\ref{lem:crit-class-K}.
  The field $K$ is large, and so we obtain a formula $\varphi_K$ as in (1') from \cite[Theorem~1.4]{PP}.
  We write $v$ not only for the valuation on $K$ itself, but also for its unique
  extension to a discrete valuation on every finite extension of $K$.
  By \cite[Theorem~1.4]{FehmPrestel_definability-valns} (after Ax) there is an $\Lring$-formula $\xi(x)$
  such that, for each finite extension $L'/K$, $\xi(L')$ is the valuation ring of this extended valuation on $L'$.
  To check condition (2), let $L/K$ be a finite extension.
  Let $\pi \in L$ be a uniformiser for the valuation $v$ on $L$.
  Since the residue field $Kv$ lies in $\mathcal{K}$, there exists an $\Lring(Kv)$-formula $\psi_{Lv}(x)$
  such that $\psi_{Lv}(Lv) = Lv$, and for every finite extension $\lambda/Lv$,
  either $\psi_{Lv}(\lambda) = Lv$ or $\psi_{Lv}(\lambda) = \emptyset$.
  This straightforwardly means that for the $\Lring(Kv)$-sentence $\theta_{Lv}$ given by $\forall x \psi_{Lv}(x)$
  we have $Lv \models \theta_{Lv}$,
  but every finite proper extension of $Lv$ does not satisfy $\theta_{Lv}$.

  Now build an $\Lring(L)$-sentence $\theta_L$ such that, for a finite extension $L'/L$,
  $L' \models \theta_L$ expresses that $\pi$ is a uniformiser for the valuation ring $\xi(L')$,
  and the residue field of $\xi(L')$ satisfies $\theta_{Lv}$.
  Then certainly $L \models \theta_L$ by construction.
  On the other hand, for a proper finite extension $L'/L$,
  since $v$ is defectless,
  either the value group $vL'$ of $\xi(L')$ is strictly larger than $vL$ and so $\pi$ is not a uniformiser,
  or the residue field $L'v$ of $\xi(L')$ is a finite proper extension of $Lv$ and so does not satisfy $\theta_{Lv}$.
  Thus $L' \not\models \theta_L$.
\end{proof}

To treat further classes of fields, we wish to establish a definability result
under a smallness condition for $n$-th power classes, by combining ideas from \cite{PP} and \cite{FG}.
We first require the following lemma, which we prove for lack of a reference.
\begin{lemma}\label{lem:few-invertible}
  Let $B$ be an integral domain finitely generated over a field $K$.
  If $x \in B$ is not algebraic over $K$, then
  \begin{enumerate}[\rm(a)]
  \item there are only finitely many $c \in K$ with $x-c \in B^\times$, and
  \item there is no subfield of $B$ containing $x$.
  \end{enumerate}
\end{lemma}
\begin{proof}
  We consider the $K$-algebra embedding $K[x] \to B$.
  By \cite[Corollary~14.5]{Eisenbud} (an algebraic version of Chevalley's theorem in algebraic geometry),
  for
  every maximal ideal $\mathfrak{m}$ of $K[x]$ outside a finite set $\mathcal{M}$,
  there exists a prime ideal $\mathfrak{p}$ of $B$ with $\mathfrak{p} \cap K[x] = \mathfrak{m}$.

  If $c \in K$ is such that $x-c \in B^\times$, then no prime ideal of $B$ contains $x-c$,
  and so the maximal ideal $(x-c)$ of $K[x]$ 
  lies in $\mathcal{M}$,
  which yields (a).
  For (b),
  if $x$ is contained in a subfield of $B$,
  then for every non-zero polynomial $p$ over the prime field, we have $p(x) \in B^\times$,
  and so for every irreducible factor $q \in K[x]$ of $p$, there is no prime ideal of $B$ containing $q(x)$,
  contradicting the finiteness of $\mathcal{M}$.
\end{proof}

\begin{lemma}\label{lem:def-alg-closure-small-powers}
  Let $n > 1$ and $r > 0$.
  There exists an $\Lring$-formula $\varphi(x)$ such that
  $\varphi(B) = \overline{K}\cap B$
  for every integral domain $B$ finitely generated over 
  an infinite field $K$ with characteristic not dividing $n$ and $(K^\times : K^{\times n}) \leq r$.
\end{lemma}
\begin{proof}
We combine the proof of the non-uniform \cite[Theorem~1(2)]{FG} with the strategy from \cite{PP}.
We may suppose that $n \geq 3$: indeed, every field $K$ of characteristic not $2$ with $(K^\times : K^{\times 2}) \leq r$
also satisfies $(K^\times : K^{\times 4}) = (K^\times : K^{\times 2}) \cdot (K^{\times 2} : K^{\times 4}) \leq r^2$,
so we may replace $n=2$ by $n=4$ at the expense of replacing $r$ by $r^2$.
Let $C_{a}\colon y^n=f_a(x)$ be a non-isotrivial one-parameter family of superelliptic curves of genus at least $2$, e.g.~take $f_a= x(x-1)(x-a)(x-a-1)$.
(For the non-isotriviality note that the four roots have non-constant cross-ratio $\frac{a^2}{a^2-1}$.)
Then for $b\neq 0$ the twisted family
$C_{a,b}\colon by^n=f_a(x)$ is still non-isotrivial and of genus at least $2$.

Let $B$ be a ring.
For $a,b_1,\dots,b_r \in B$ let $D_{a,\underline{b}}$ be the projection of $\bigcup_{i=1}^r C_{a,b_i}(B)$ onto the $x$-coordinate,
and let 
$$
 E_{a,\underline{b}} := \left\{ x \in B \,:\, \forall c \in D_{a,\underline{b}} (x = c \vee x-c \in B^\times) \right\}.
$$ 
Note that $D_{a,\underline{b}}$ and $E_{a,\underline{b}}$ are uniformly definable with parameters $a$ and $\underline{b}$.
Finally, we define the formula $\varphi(x)$ so that $\varphi(B)$ is the union of all those $E_{a,\underline{b}}$ which are fields.

To show that $\varphi$ is as desired, suppose $B$ is an integral domain finitely generated over a field $K$.
Let $K':=\overline{K}\cap B$.
Since $\varphi(B)$ is a union of subfields of $B$, we have $\varphi(B) \subseteq K'$ by Lemma~\ref{lem:few-invertible}(b).
Suppose now that in addition $(K^\times : K^{\times n}) \leq r$.
Fix $b_1, \dotsc, b_r \in K^\times$ with $\bigcup_{i=1}^r b_i K^{\times n} = K^\times$.
By the definition of $D_{a,\underline{b}}$, this implies that $K \subseteq D_{a,\underline{b}}$ for every $a \in K$.
Let $F$ be the quotient field of $B\overline{K}$.
We shall show that $D_{a,\underline{b}} \subseteq K'$ for some $a \in K$.
For this it suffices to show that we can pick $a \in K$ with $C_{a,b_i}(F) = C_{a,b_i}(\overline{K})$
for every $i$, and this is essentially proven in \cite[Lemma~2.2]{PP}:
Since $C_{a,b_i}$ is non-isotrivial of genus at least $2$,
there is a finite set $S_i\subseteq \overline{K}$ such that $C_{a,b_i}(F)=C_{a,b_i}(\overline{K})$
for every $a\in \overline{K}$ not in $S_i^{p^\infty}:=\{s^{p^k}\colon s\in S_i,k\in\mathbb{N}\}$,
where $p$ is the characteristic exponent of $K$.
So any $a\in K$ not in $S_0^{p^{\infty}}$, where $S_0=\bigcup_{i=1}^rS_i$ is finite, will work,
and as $K$ is infinite, there are infinitely many such $a$, see the proof of~\cite[Lemma~2.1]{PP}.
For our choice of $a$ and $\underline{b}$ in $K$ we therefore have $K \subseteq D_{a,\underline{b}} \subseteq \overline{K} \cap B = K'$.
Now Lemma~\ref{lem:few-invertible}(a) shows that $E_{a,\underline{b}} = K'$, and thus $\varphi(B) = K'$.
\end{proof}

We now apply this to various classes of fields with small absolute Galois groups.
See \cite{FehmJahnke} for the relation between small absolute Galois groups and finite index of $n$-th powers.
In the following proposition, a {\em full formation of finite groups}
is
a set $\mathcal{C}$ of isomorphism classes of finite groups closed under taking quotients, subgroups and extensions, see \cite[§17.3]{FriedJarden}.
It coincides with the notion of an {\em extension closed variety of finite groups} in \cite[§2.1]{RZ}.
For the existence of free pro-$\mathcal{C}$ groups see
\cite[Proposition~17.4.2]{FriedJarden} respectively \cite[Proposition~3.3.6]{RZ}.

\begin{proposition}\label{prop:free-Galois-class-K} 
  Let $K$ be a field of finite exponent of imperfection whose absolute Galois group is
  free pro-$\mathcal{C}$ of rank $2 \leq e < \infty$,
  where
  $\mathcal{C}$ is a nontrivial full formation of finite groups.
  Then $K \in \mathcal{K}$.
\end{proposition}
\begin{proof}
  We verify conditions (1) and (2') of Lemma~\ref{lem:crit-class-K}.
  Let $n > 1$ be not divisible by the characteristic of $K$.
  Note that $K$ is necessarily infinite.
  Since the absolute Galois group of $K$ is finitely generated, we have $(K^\times : K^{\times n}) < \infty$,
  and so Lemma~\ref{lem:def-alg-closure-small-powers} yields (1).

  For (2'), let $p$ be a prime number such that $\mathbb{Z}/p\mathbb{Z} \in \mathcal{C}$.
  Let $L/K$ be a finite extension.
  By the profinite Nielsen--Schreier formula \cite[Proposition~17.6.2]{FriedJarden},
  the absolute Galois group of $L$ is free pro-$\mathcal{C}$ of rank $f = 1 + (e-1)[L : K]_s$,
  where $[L : K]_s$ is the separable extension degree.
  In particular, $L$ admits a finite Galois extension with Galois group $(\mathbb{Z}/p\mathbb{Z})^f$,
  but none with Galois group $(\mathbb{Z}/p\mathbb{Z})^{f+1}$.
  Similarly, every proper finite separable extension $L'/L$
  has absolute Galois group free pro-$\mathcal{C}$ of rank $f' = 1 + (f-1)[L' : L] > f$,
  and so $L'$ admits a finite Galois extension with Galois group $(\mathbb{Z}/p\mathbb{Z})^{f+1}$.
  Thus, the first-order $\Lring(L)$-sentence $\theta'$ expressing that there is no finite Galois extension
  with Galois group $(\mathbb{Z}/p\mathbb{Z})^{f+1}$ distinguishes $L$ from all its proper finite separable extensions,
  yielding (2').
\end{proof}

\begin{example}
  Proposition~\ref{prop:free-Galois-class-K} in particular applies when the absolute Galois group of $K$
  is a free profinite group, free prosolvable group, or free pro-$S$ group for a non-empty set of primes $S$,
  all of rank $2 \leq e < \infty$.
\end{example}

\begin{proposition}\label{prop:pronilpotent-class-K}
  Let $K$ be a field of finite exponent of imperfection whose absolute Galois group
  is finitely generated, virtually pro-nilpotent and pro-$S$,
  where $S$ is a finite set of prime numbers.
  Then $K \in \mathcal{K}$.
\end{proposition}
\begin{proof}
  We verify conditions (1) and (2') of Lemma~\ref{lem:crit-class-K},
  where (1) is obtained exactly like in the proof of Proposition \ref{prop:free-Galois-class-K}.
  For (2'), let $L$ be a finite extension of $K$.
  Then the absolute Galois group of $L$ is itself finitely generated (see \cite[Proposition~2.5.5]{RZ}), virtually pro-nilpotent and pro-$S$.
  It suffices to show that $L$ admits only finitely many minimal finite separable proper extensions,
  i.e.\ finite separable proper extensions $L_1, \dotsc, L_n$ such that every finite separable proper extension
  $L'/L$ contains some $L_i$:
  indeed, then we may let $f_1, \dotsc, f_n \in L[X]$ be minimal polynomials for generators of the $L_i$,
  and $L$ is distinguished from each finite separable proper extension $L'/L$ by the fact that none
  of the $f_i$ have a zero in $L$,
  yielding an $\Lring(L)$-sentence $\theta_L'$ as required for (2').
  To establish the claim, by Galois theory it suffices to show that the absolute Galois group $G_L$ of $L$
  has only finitely many maximal open subgroups.
  This is equivalent to showing that the Frattini group $\Phi(G_L)$ (see \cite[§22.1]{FriedJarden})
  has finite index in $G_L$.
  Let $H \unlhd G_L$ be a pro-nilpotent open normal subgroup.
Since $G_L$ is finitely generated, so is $H$ \cite[Proposition~2.5.5]{RZ}.
Since $H$ is also pro-nilpotent, in particular pro-supersolvable, and pro-$S$ with $S$ finite,
it follows that $\Phi(H)$ is open in $H$ \cite[Proposition~2.8.11]{RZ}.
As $\Phi(H) \subseteq \Phi(G_L)$
\cite[Lemma~22.1.4(c)]{FriedJarden},
this finishes the proof.
\end{proof}

\begin{example}
  Proposition~\ref{prop:pronilpotent-class-K} in particular applies when the absolute Galois group of $K$
  is a finite product of groups $\mathbb{Z}_p$ for varying $p$.
\end{example}

We also observe that some of our results on the class $\mathcal{K}$, as well as Theorem~\ref{thm:intro_main},
are sharp in the sense that various hypotheses
cannot be dropped.
\begin{proposition}\label{prop:limitation}
  Let $K$ be a field satisfying one of the following properties:
  \begin{enumerate}
  \item $K$ is separably closed of infinite exponent of imperfection;
  \item $K$ is pseudofinite;
  \item $K$ is an $\omega$-free PAC field of characteristic zero.
  \end{enumerate}
  Then for every $\Lring(K)$-sentence $\varphi$ satisfied by $K$, there exists a proper finite extension $L/K$
  also satisfying $\varphi$.
  In particular, $K$ 
  does not admit QFA formulas with respect to the class of its finite extensions,
  and does not lie in $\mathcal{K}$.
\end{proposition}
\begin{proof}
In all three cases, 
it suffices to find a family $(L_i)_{i\in I}$ of proper finite extensions of $K$ such that some ultraproduct of the $L_i$ is an elementary extension of $K$,
  since then every sentence satisfied by $K$ is also satisfied by some $L_i$.

  In case (1), let $(\beta_i)_{i\in I}$ be a $p$-basis of $K$.
  Each $L_i:=K(\beta_i^{1/p})$ is an extension of $K$ of degree $p$, in particular itself separably closed of characteristic $p$
  and infinite exponent of imperfection.
  Then any non-principal ultraproduct $L$ of the $L_i$ is a separable extension of $K$,
  since for every finite subset $J\subseteq I$, 
  the family $(\beta_j)_{j\in J}$ is $p$-independent in $L_i$ for all $i\in I\setminus J$.
  Any separable extension of separably closed fields of the same exponent of imperfection is elementary \cite[Corollary~20.4.3]{FriedJarden},
  and so $L$ is an elementary extension of $K$,
  finishing this case of the proof.

  In case (2),
  for every prime number $\ell$, let $L_\ell$ be the unique extension of $K$ of degree $\ell$.
  Then every $L_\ell$ is itself pseudofinite,
  and any non-principal ultraproduct of the $L_\ell$ is regular over $K$:
  as $K$ is perfect, it suffices to check that no proper finite extension of $K$ embeds into infinitely many $L_\ell$,
  which is clear for degree reasons.
  Any regular extension of pseudofinite fields is elementary \cite[Proposition~20.10.2(b)]{FriedJarden},
  so we close as before.

Case (3) works very similarly.
For example, let $(L_i)_{i\in I}$ be the (infinite) family of quadratic extensions of $K$, which are all again $\omega$-free and PAC,
see \cite[Lemma~4.2]{Jarden95} respectively \cite[Corollary~11.2.5]{FriedJarden}.
Thus any non-principal ultraproduct $L$ of the $L_i$ is a regular extension of $K$,
and $\omega$-free PAC,
hence an elementary extension of $K$ by \cite[Theorem 27.2.3]{FriedJarden}.

 The `in particular' part follows immediately with Proposition~\ref{prop:class-K-qfa}.
\end{proof}

In particular, (1) shows that finiteness of the exponent of imperfection in 
Theorem \ref{thm:intro_main}(b) cannot be dropped,
(2) shows that finiteness of $S$ in 
Theorem \ref{thm:intro_main}(c) cannot be dropped,
and that the case $e=1$ in
Theorem \ref{thm:intro_main}(d) has to be excluded,
as pseudofinite fields have absolute Galois group $\hat{F}_1=\hat{\mathbb{Z}}$,
and (3),
applied to a countable PAC field of characteristic zero with absolute Galois group $\hat{F}_\omega$,
shows that also the case $e=\infty$ has to be excluded.
On the other hand, the example $K=\mathbb{C}(\!(t)\!)$, which is in $\mathcal{K}$ 
by Example \ref{ex:ACF} and Proposition \ref{prop:dvf-class-K},
shows that absolute Galois group $\hat{\mathbb{Z}}$
by itself is not enough to force $K\notin\mathcal{K}$.

To end this section, we show that we have QFA results not only for algebras over fields in $\mathcal{K}$,
but also over certain discrete valuation rings with residue field in $\mathcal{K}$.
\begin{lemma}\label{lem:qfa-small-ext-dvr}
  Let $A$ be a henselian discrete and defectless valuation ring with residue field in $\mathcal{K}$.
  Then the class of integral domains $A' \supseteq A$ with $\Frac(A')/\Frac(A)$ finite admits QFA formulas in $\Lring(A)$.
  Each such integral domain is finitely generated over $A$.
\end{lemma}
\begin{proof}
  Let $\pi \in A$ be a uniformiser, and write $K := \Frac(A)$.
  Let $A' \supseteq A$ be an integral domain with $K' := \Frac(A')$ finite over $K$.
  Suppose first that $\pi$ is invertible in $A'$.
  Then $A'$ contains $A[\pi^{-1}] = K$.
  Since $A' \subseteq K'$ consists of elements algebraic over $K$,
  it follows that $A'$ is itself a finite field extension of $K$.
  Since $K \in \mathcal{K}$ by Proposition~\ref{prop:dvf-class-K}, we obtain that $A'$ admits QFA formulas in $\Lring(K)$
  with respect to the class of finite field extensions of $K$ by Proposition~\ref{prop:class-K-qfa}.
  Any such QFA formula may be taken to be in $\Lring(A)$ by rewriting constants,
  and then the conjunction of such a QFA formula with $\exists x (\pi x = 1)$
  is a QFA formula with respect to the class of integral domains at hand.

  Thus we may suppose henceforth that $\pi$ is not invertible in $A'$.
  Let $\widetilde{A'}$ be the integral closure of $A'$ in $K'$.
  It contains the integral closure $\widetilde{A}$ of $A$ in $K'$.
  This is the intersection of the prolongations of the discrete valuation ring $A$ to $K'$ \cite[Proposition~2.4.1]{FriedJarden}.
  Since $A$ is henselian, there is only one such prolongation, so $\widetilde{A}$ is a discrete valuation ring.
  A proper overring of a discrete valuation ring is a field,
  but we know that $\widetilde{A'}$ cannot be a field since $A'$ is not a field.
  Therefore $\widetilde{A'} = \widetilde{A}$,
  and so $A'$ is integral over $A$.
  Since $A$ is defectless, $\widetilde{A}$ is finite over $A$ \cite[Chapitre~VI, §~8, No~5, Théorème~2]{Bourbaki_AlgComm567},
  and hence so is $A'$.
  In particular, $A'$ is finitely generated over $A$.
  By Remark~\ref{rem:QFA}, it suffices to find a QFA formula
  for some choice of generators $b_1, \dotsc, b_n$ of $A'$ as an $A$-module.

  As $\widetilde{A} \subseteq K' = A'[\pi^{-1}]$
  and $\widetilde{A}$ is finite over $A$,
  we see that $\widetilde{A} \subseteq \pi^{-d} A'$ for some $d \geq 0$.
  In particular, $\widetilde{A}/A'$ is annihilated by $\pi^d$.
  It is therefore an $A$-module of finite length,
  and a fortiori an $A'$-module of finite length.
  This means that there is a finite chain of $A'$-modules
  \[ \widetilde{A} = M_0 \supset M_1 \supset \dotsb \supset M_k = A', \]
  $k \geq 0$, such that each quotient $M_i/M_{i+1}$ is a simple $A'$-module.

  Let $A'' \supseteq A$ be another integral domain with $\Frac(A'')/K$ finite,
  and let $c_1, \dotsc, c_n \in A''$.
  We claim that there exists an $A$-algebra isomorphism $A' \to A''$ sending the $b_i$ to the $c_i$
  if and only if the following conditions hold:
  \begin{enumerate}
  \item $\pi$ is not invertible in $A''$;
  \item there is a (necessarily unique) $A$-algebra embedding $f \colon A' \to A''$ sending the $b_i$ to the $c_i$;
  \item this extends to a $K$-isomorphism $K' \to \Frac(A'')$;
  \item for each $i = 0, \dotsb, k-1$ the inclusion $A''f(M_i) \supseteq A''f(M_{i+1})$
    of $A''$-submodules of $\Frac(A'')$ is strict.
  \end{enumerate}

  Let us observe that the claim suffices for the existence of a QFA formula for $b_1, \dotsc, b_n$,
  since each point can be expressed in first-order terms:
  for (2), we use Lemma~\ref{lem:formula_embed};
  for (3), we use that $K \in \mathcal{K}$ and so $K'$ admits QFA formulas;
  for (4), we use that each $M_i$ is finitely generated as an $A'$-module and we may express generators
  in terms of the $b_i$.

  It remains to establish the claim.
  It is clear that if an $A$-algebra isomorphism $A' \to A''$ sending the $b_i$ to the $c_i$
  exists, then all conditions are satisfied,
  so suppose conversely that all conditions are satisfied.
  We may use $f$ to identify $A'$ with a subring of $A''$,
  so that $A'' \supseteq A'$ and the $b_i$ are identified with the $c_i$.
  We must show that $A'' = A'$.
  Condition (3) yields that $\Frac(A'') = K'$.
  Using (1), we obtain as above that $\widetilde{A'} = \widetilde{A}$ is also the integral closure of $A''$
  in its fraction field.
  If $A'' \supseteq A'$ is a proper extension, then the $A'$-module
  $\widetilde{A}/A''$ is a proper quotient of $\widetilde{A}/A'$ and so has length smaller than $k$.
  However, this contradicts (4), which expresses that $\widetilde{A}/A''$
  has length at least $k$ even as an $A''$-module.
\end{proof}

\begin{proposition}\label{prop:dvr-res-class-K-qfa}
  Let $A$ be a henselian discrete and defectless valuation ring with residue field in $\mathcal{K}$.
  Then the class of finitely generated $A$-algebras\footnote{Note that it is not required that the algebra structure map $A \to B$ is injective.} $B$ which are integral domains
  admits QFA formulas in $\Lring(A)$.
\end{proposition}
\begin{proof}
  Let $\pi \in A$ be a uniformiser.
  Let $B$ be a finitely generated $A$-algebra which is an integral domain,
  and
  let $b_1, \dotsc, b_n$ be a system of generators of $B$ as an $A$-algebra.
  If the structure map $A \to B$ is not injective, its kernel is the unique non-zero prime ideal $(\pi)$ of $A$.
  In particular, this condition is characterised by the
  $\L_{\mathrm{ring}}(A)$-sentence $\pi = 0$,
  and $B$ is an algebra over the residue field $A/(\pi) \in \mathcal{K}$.
  By Proposition~\ref{prop:class-K-qfa}, $B$ admits a QFA formula, say $\varphi_0(x_1, \dotsc, x_n)$ in $\Lring(A/(\pi))$,
  for the generators $\underline{b}$ with respect to the class of integral domains finitely generated over $A/(\pi)$.
  Rewrite $\varphi_0(\underline{x})$ to an $\Lring(A)$-formula $\varphi_1(\underline{x})$ by replacing each constant for an element of $A/(\pi)$
  by a constant for an arbitrary lift in $A$.
  Then $\varphi_1(\underline{x}) \wedge \pi=0$ is a QFA formula in $\Lring(A)$ for $B$ with respect to the generators $\underline{b}$.

  We may suppose henceforth that $A \to B$ is injective,
  so $\Frac(B)$ contains $K:=\Frac(A)$.
  We proceed in analogy to Proposition~\ref{prop:class-K-qfa}.
  We let $A' :=  \overline{K}\cap B$.
  Note that $\Frac(A')$ is a finite field extension of $K$,
  since it is contained in the finitely generated extension field $\Frac(B)$.
  By Lemma~\ref{lem:qfa-small-ext-dvr}, $A'$ is finitely generated over $A$,
  and admits QFA formulas with respect to the class of such $A'$.
  Let $\chi_{A'}(x_1, \dotsc, x_k)$ be such a QFA formula for a fixed tuple $a_1, \dotsc, a_k$ of generators of $A'$ as an $A$-algebra.
  Since $K$
  is large,
  by \cite[Theorem~1.4]{PP} and interpreting ${\rm Frac}(B)$ in $B$ there is an $\Lring$-formula $\varphi(x)$ defining $A'$ in $B$,
  which is uniform across all $B$.
  Then
  $$
   \pi \neq 0 \wedge \forall z \varphi(z) \wedge \chi_{A'}(x_1, \dotsc, x_k)
   $$
   is a QFA formula for $A'$ with respect to $a_1, \dotsc, a_k$
  and the class of all finitely generated $A$-algebras which are integral domains.
  Thus we may henceforth suppose that $B \neq A'$, and so $\Frac(B)$ is transcendental over $\Frac(A')$.

  Let $\chi_{A'}'(x_1, \dotsc, x_k)$ be the relativisation of $\chi_{A'}$ to the set of elements satisfying $\varphi(x)$
  (in particular asserting $\varphi(x_i)$ for each $i$).
  Theorem~\ref{thm:qfa-pairs-domains} gives a QFA formula $\chi_{B}(y_1, \dotsc, y_n)$ for $B$ with respect to the generators $b_1, \dotsc, b_n$
  and the class of integral domains 
  containing and 
  finitely generated over $A'$ with fraction field transcendental over $\Frac(A')$,
  in the language of pairs of rings with constants from $A'$.
  We may rewrite $\chi_{B}(\underline{y})$ as $\theta(\underline{a}, \underline{y})$ with a formula $\theta$ of the same language, only using constants from $A$.
  Let $\theta'(\underline{x}, \underline{y})$ be the formula in the language of rings with constants from $A$
  obtained from $\theta(\underline{x}, \underline{y})$ by interpreting the subring sort as the set of elements satisfying $\varphi$.
  Now let $\chi(x_1, \dotsc, x_k, y_1, \dotsc, y_n)$ be the $\Lring(A)$-formula
  \[ 
   \pi \neq 0 \wedge \exists z \neg \varphi(z) \wedge \chi_{A'}'(\underline{x}) \wedge \theta'(\underline{x}, \underline{y}). \]
  This is a QFA formula for $B$ with respect to the system of generators $a_1, \dotsc, a_k, b_1, \dotsc, b_n$,
  which suffices by Remark \ref{rem:QFA}.
\end{proof}

\section{Quasi-finite axiomatizability for algebras}
\label{sec:qfa_algebras}

\noindent
In this final section we follow \cite{AKNS} to deduce the general case of finitely generated $A$-algebras from  the case of integral domains,
and assemble the proof of Theorem \ref{thm:intro_main} from the introduction.

\begin{proposition}\label{prop:qfa-int-algs-to-all-algs}
  Whenever $A$ is a noetherian domain such that
  the class $\mathcal{D}$ of finitely generated $A$-algebras which are integral domains admits QFA formulas (in $\Lring(A)$),
  then also the class $\mathcal{A}$ of all finitely generated $A$-algebras admits QFA formulas.
\end{proposition}
\begin{proof}
  This is shown in \cite[§7]{AKNS} for the case $A = \mathbb{Z}$ in the language $\Lring$.
  Essentially the same proof works in the present more general setting, as we now sketch.
  First observe that every 
  $B\in\mathcal{D}$
  admits QFA formulas with respect
  to
  $\mathcal{A}$:
  indeed, if $\varphi(x_1, \dotsc, x_n)$
  is a QFA formula for some tuple $b_1,\dots,b_n$ of generators of $B$
  with respect to $\mathcal{D}$,
  then 
  $$
   \varphi(\underline{x}) \wedge 0 \neq 1 \wedge \forall x, y (xy = 0 \rightarrow x = 0 \vee y = 0)
 $$ is a QFA formula for $b_1, \dotsc, b_n$
  with respect to $\mathcal{A}$.

  Now let $B\in\mathcal{A}$. 
  Then $B$ is noetherian, and so has only finitely many minimal prime ideals,
  the intersection of which is the nilradical.
  If there are no minimal primes, then $B$ is the zero ring, which evidently admits QFA formulas,
  so we assume that this is not the case.
  Therefore we may enumerate the minimal prime ideals with repetition as $P_1, \dotsc, P_k$, $k \geq 1$,
  such that the product $P_1 \dotsm P_k$ is the zero ideal.
  Each $B/P_i$ lies in $\mathcal{D}$,
  and therefore admits QFA formulas
  with respect to $\mathcal{A}$.
  By induction, it now suffices to show that if $B$ is a finitely generated $A$-algebra
  with two ideals $I$, $J$ with $I \cdot J = 0$ such that $B/I$ and $B/J$ admit QFA formulas
  with respect to $\mathcal{A}$,
  then the same holds for $B$.

  This statement is proven in \cite[Lemma~7.4]{AKNS} for $A=\mathbb{Z}$ in $\Lring$,
  and again one can directly follow this proof; we outline the details.
  The ideal $I$ of $B$ is finitely generated since $B$ is noetherian,
  and may be viewed as a finitely generated $B/J$-module since $I \cdot J = 0$.
  Given that $B/J$ admits QFA formulas with respect to $\mathcal{A}$,
  it is easy to deduce that the pair structure $(B/J, I)$,
  where the second sort is seen as a module over the first sort,
  admits QFA formulas with respect to the class of pairs of finitely generated $A$-algebras and
  finite modules thereover (cf.\ \cite[Lemma~7.2]{AKNS}).
  For an $A$-algebra $B'$ with ideals $I'$, $J'$ with $I' \cdot J' = 0$,
  and an $A$-algebra homomorphism $f \colon B \to B'$ with $f(I) \subseteq I'$ and $f(J) \subseteq J'$,
  if $f$ induces an isomorphism $(B/J, I) \isoto (B'/J', I')$ and an isomorphism $B/I \isoto B'/I'$,
  then $f$ is an isomorphism (see \cite[Lemma~1.11]{AKNS}).
Since $B$ is finitely presented, the existence of some homomorphism $f\colon B\to B'$ can be expressed with an $\Lring(A)$-formula for a tuple of generators $b_1,\dots,b_n$ of $B$ like in Lemma \ref{lem:formula_embed},
and we can also write generators of $I$ and $J$ in terms of $b_1,\dots,b_n$ and express that $I\cdot J=0$.
We can moreover use QFA formulas for the corresponding tuples of generators of $(B/J,I)$ and $B/I$ to express that the induced maps on $(B/J,I)$ and $B/I$ are isomorphisms, i.e.~that $f$ is an isomorphism.
By Remark \ref{rem:QFA}, this suffices.
\end{proof}

\begin{corollary}\label{cor:qfa-class-K-all-algs}
  Let $A$ be either a field in the class $\mathcal{K}$,
  or a henselian discrete and defectless valuation ring with residue field in $\mathcal{K}$.
  Then the class of all finitely generated $A$-algebras admits QFA formulas in $\Lring(A)$.
\end{corollary}
\begin{proof}
  This follows from combining Proposition~\ref{prop:class-K-qfa}, Proposition~\ref{prop:dvr-res-class-K-qfa}
  and Proposition~\ref{prop:qfa-int-algs-to-all-algs}.
\end{proof}

\begin{proof}
[Proof of Theorem \ref{thm:intro_main}]

First recall that we proved that each of the fields in (a)--(d) lies in the class $\mathcal{K}$ from Definition \ref{def:class_K}:
For (a) this is Proposition \ref{prop:fg_classK},
for (b) and (c) it follows from
Proposition \ref{prop:pronilpotent-class-K},
and for (d) from
Proposition \ref{prop:free-Galois-class-K}.
By Proposition \ref{prop:dvf-class-K}, the class $\mathcal{K}$
therefore also contains the 
fields in (e),
namely the
fraction fields of defectless henselian DVRs with residue field as in (a)--(d).

By Corollary~\ref{cor:qfa-class-K-all-algs},
for $A$ a field as in (a)--(e) or a DVR as in (e),
the class of all finitely generated $A$-algebras admits QFA formulas.
Taking the special case $n=0$ in the definition of QFA formulas (Definition \ref{def:QFA}) yields,
for each finitely generated $A$-algebra $B$, the sentence $\varphi_B$ claimed in the theorem.
\end{proof}

Note that although Theorem \ref{thm:intro_main} only states the existence of a \emph{sentence}
characterising isomorphism of $A$-algebras,
i.e.\ a QFA formula for the empty tuple (Definition \ref{def:QFA}), 
the proof gives QFA formulas for arbitrary tuples.
This stronger notion of admitting QFA formulas is in fact necessary to make the induction in the proof of Proposition \ref{prop:qfa-int-algs-to-all-algs} work.

\begin{remark}
For base rings $A$ of cardinality $|A|\leq 2^{\aleph_0}$,
the finitely generated $A$-algebras might in principle also be characterized by their $\Lring$-theories (rather than by a single $\Lring(A)$-sentence).
For results in this direction for {\em function fields} of one variable over $\mathbb{Q}_p$ see \cite{Tran}.
\end{remark}

\end{document}